\documentclass[a4paper,reqno,11pt]{amsart}
\usepackage{mathrsfs}
\usepackage{txfonts}
\usepackage{amssymb}
\usepackage{amsfonts,amsmath,amsthm,amssymb,stmaryrd,esint,extarrows,chemarrow}
\usepackage[numbers,sort&compress]{natbib}
\usepackage{booktabs,tabularx}

\usepackage{subfigure}
\usepackage{float}
\IfFileExists{mathdots.sty}{\usepackage{mathdots}}{}
\usepackage{graphicx}
\usepackage{placeins}
\makeatletter
\@namedef{subjclassname@2020}{\textup{2020} Mathematics Subject Classification}
\makeatother

\usepackage[T1]{fontenc}
\usepackage{lmodern}

\newtheorem{Theorem}{Theorem}[section]
\newtheorem{Lemma}{Lemma}[section]
\newtheorem{Proposition}{Proposition}[section]
\newtheorem{Remark}{Remark}[section]

\numberwithin{equation}{section}
\usepackage[left=1 in, right=1 in,top=1 in, bottom=1 in]{geometry}

\def\XXint#1#2#3{{\setbox0=\hbox{$#1{#2#3}{\int}$ }
\vcenter{\hbox{$#2#3$ }}\kern-.6\wd0}}

\DeclareMathOperator{\diver}{div}

\def\r3{\mathbb{R}^3}
\newcommand{\na}{\nabla}

\newcommand{\De}{\Delta}

\newcommand{\pa}{\partial}

\providecommand{\bm}{\boldsymbol}
\providecommand{\tr}{\operatorname{tr}}

\def\leq{\leqslant}

\let\sss= \scriptscriptstyle

\allowdisplaybreaks
\newcommand{\newplot}[2]{\includegraphics[width=#1]{#2}}
\begin{document}
\bibliographystyle{plain}

\title[Non-isothermal viscoelastic fluids]{Stability analysis and finite volume approximation of non-isothermal incompressible viscoelastic flows in bounded domains}
\author{Changjuan Zhang}
\address{School of Mathematical Sciences, Key Laboratory of Mathematical Foundation and Computation in Nonlinear Sciences of Guangdong Higher Education Institutes, South China Normal University, Guangzhou, Guangdong 510631, China.}
\email[C. Zhang]{cjzhang@m.scnu.edu.cn}
\author{Yong Wang$^\ast$}
\address{School of Mathematical Sciences, Key Laboratory of Mathematical Foundation and Computation in Nonlinear Sciences of Guangdong Higher Education Institutes, South China Normal University, Guangzhou, Guangdong 510631, China.}
\email[Y. Wang]{wangyongxmu@163.com}
\author{Wenpei Wu$^\ast$}
\address{School of Mathematics and Computational Science, Xiangtan University, Xiangtan, 411105, China.}
\email[W.P. Wu]{wenpeiwu16@163.com}
\thanks{Co-corresponding author: Yong Wang, Wenpei Wu.}
\thanks{
This work was partially supported by National Key R\&D Program of China (No. 2021YFA1002900).
Changjuan Zhang was partially supported by the NSF of China (No. 12101251).
Yong Wang was partially supported by Guangdong Provincial Key Laboratory of Applied Mathematics and Artificial Intelligence (No. 2026B1212020015).
Wenpei Wu was partially supported by the Hunan Provincial Natural Science Foundation of China (No. {2025JJ60069}) and the NSF of China (No. 12401298).
}

\begin{abstract}
We study the initial-boundary value problem for the incompressible non-isothermal elastic Navier--Stokes equations. For initial data close to a constant equilibrium state in $H^2$, we prove the global existence and uniqueness of the solution and its exponential decay to equilibrium. We also construct a finite volume approximation in two and three dimensions, and prove the positivity of the numerical temperature and a fully discrete relative free energy identity. Numerical experiments concern the accuracy of the scheme and the evolution of small perturbations.
\end{abstract}
\keywords{Elastic Navier-Stokes equations; Initial-boundary value problems; Global solution; Exponential stability.}
\subjclass[2020]{35Q35; 76A10; 35B40; 65M08; 65M12.}

\maketitle
\section{Introduction}

We consider the initial-boundary value problem for the incompressible non-isothermal elastic Navier--Stokes equations
\begin{align}\label{1.1}
\begin{cases}
\diver \bm{u}=0,\\
\bm{u}_t+\bm{u}\cdot\nabla \bm{u}+\nabla p=\mu \Delta \bm{u}+c^2\diver ( \mathbb{F}\mathbb{F}^\top),\\
\mathbb{F}_t+\bm{u}\cdot\nabla \mathbb{F}=\nabla \bm{u}\mathbb{F},\\
\theta_t+\bm{u}\cdot\nabla \theta=2\mu\mathcal{D}(\bm{u}):\mathcal{D}(\bm{u})+\kappa \Delta \theta,
\end{cases}
\end{align}
with the initial and boundary conditions
\begin{align}\label{1.2}
\begin{cases}
(\bm{u}, \mathbb{F},\theta)(\bm{x},t)|_{t=0}=(\bm{u}_0, \mathbb{F}_0, \theta_0)(\bm{x}), & \bm{x}\in\Omega,\\
\bm{u}|_{\partial\Omega}=\bm{0}, & t>0,\\
\theta|_{\partial\Omega}=\bar{\theta}, & t>0.
\end{cases}
\end{align}
Here, $\mathcal{D}(\bm{u})=\frac{1}{2}\left(\nabla \bm{u}+(\nabla \bm{u})^\top\right).$ Section 3 gives a derivation of this model from the conservation laws and the second law of thermodynamics.
Here, the domain $\Omega\subset\mathbb{R}^d$ $(d=2,3)$ is a bounded region with smooth boundary. The unknown variables $\theta=\theta(\bm{x},t)$, $\bm{u}=\bm{u}(\bm{x},t)$, $\mathbb{F}=\mathbb{F}(\bm{x},t)$ denote the temperature, the velocity and the deformation gradient of viscoelastic fluids, respectively. $\bar{\theta}$ is a positive constant.  $\mu$ is the constant viscosity coefficient satisfying $\mu>0$, {$\kappa>0$ is the thermal conductivity.} The constant $c>0$ represents the speed of propagation of shear waves. For simplicity, we assume $c=\bar{\theta}=1$ .
\begingroup\par
When viscous heating cannot be neglected, as in small-scale flows with large velocity gradients, the temperature must be retained as an unknown. The heat equation then contains the quadratic source $2\mu\mathcal D(\bm u):\mathcal D(\bm u)$, while the convection and the viscous heating couple the temperature to the velocity.
\par\endgroup

Lin et al. \cite{Lin-Liu-Zhang2005} first proposed the barotropic version of the system \eqref{1.1}:
\begin{align*}
\begin{cases}
\diver  \bm{u}=0,\\
\bm{u}_t+\bm{u}\cdot\nabla \bm{u}+\nabla p=\mu \Delta \bm{u}+c^2\diver ( \mathbb{F}\mathbb{F}^\top),\\
\mathbb{F}_t+\bm{u}\cdot\nabla \mathbb{F}=\nabla \bm{u}\mathbb{F},
\end{cases}
\end{align*}
and proved the global existence and uniqueness of the small strong solution of its Cauchy problem in $\mathbb{R}^2$. Later, Chen and Zhang \cite{Chen-Zhang2006} extended this result to the $3D$ case. The two- and three-dimensional global small strong solutions were also obtained by Lei et al. \cite{Lei-Liu-Zhou2008} independently. These results were obtained in Sobolev spaces; analogous results in Besov spaces can be found in \cite{Zhang-Fang2012}. Xu, Zhang and Zhang \cite{Xu-Zhang-Zhang2013} proved the global well-posedness of a free boundary problem for the three-dimensional incompressible viscoelastic fluid system in an infinite strip and with surface tension on the upper free boundary. Hu and Lin \cite{Hu-Lin2016} showed the global existence of weak solutions in two spatial dimensions provided that the initial deformation gradient is close to the identity matrix in $L^2\cap L^\infty$ and the initial velocity is small in $L^2$ and bounded in $L^p$ for some $p>2$. Jiang, Jiang and Wu \cite{Jiang-Jiang-Wu2017} investigated the Rayleigh-Taylor (RT) problem of stratified immiscible viscoelastic fluids and obtained the results that the stratified viscoelastic RT equilibrium state is exponentially stable when the elasticity coefficient is large enough and is linearly unstable in the Hadamard sense when the elasticity coefficient is small. By employing some time-weighted energy estimates, Zhu \cite{Zhu2018} proved the first result of global small solutions without the physical assumption (div-curl structure) as given in these works mentioned above. For the initial-boundary value problem in a bounded domain, no boundary condition is imposed on $\mathbb F$. Lin and Zhang \cite{Lin-Zhang2008} introduced $\bm\varphi=\bm X-\bm x$ to treat this problem; see Section 2. Results for compressible viscoelastic fluids and related models are given in \cite{Qian2011,Qian-Zhang2010,Zhang-Fang2012} and the references therein.

Numerical approximations of viscoelastic flows must resolve the coupling between the deformation and the flow. At moderate and high Weissenberg numbers, the loss of positive definiteness of the discrete conformation tensor is a common source of instability\cite{pan2021positive}. This observation has led to schemes that preserve positive definiteness or energy dissipation at the fully discrete level\cite{minaeian2020forced}. One such approach is the logarithmic conformation formulation, in which the conformation tensor is represented by its matrix logarithm and positive definiteness follows from exponential reconstruction. This formulation has been used in a number of flow computations, often together with stabilized spatial discretizations and suitable time integration.

Finite element and finite volume methods for viscoelastic fluids have been studied in \cite{baranger1992finite,chen2013comparison,lukavcova2016error,tandis2021numerical}. She \cite{she2015numerical} discussed both methods for an isothermal two-dimensional problem in her PhD thesis. Tian et al. \cite{tian20193D} developed a solver for the isothermal three-dimensional case. For a non-isothermal compressible model, Tan, Wang and Wu \cite{tan2020mathematical} studied the modelling and qualitative properties. In the present incompressible model, the deformation equation contains both transport and stretching, and its coupling with the velocity must be retained in the energy estimate. No boundary value of $\mathbb F$ is available on a solid wall. The three-dimensional problem also leads to a larger coupled linear system at each time step.
\begingroup\par
We use a finite volume method \cite{tandis2021numerical,tian20193D} to study the relaxation towards the constant equilibrium state and the transfer of mechanical energy into heat. The viscous term in the momentum equation and the heat source in the temperature equation use the same discrete symmetric gradient. For the elastic term, we solve a transport equation for an auxiliary deformation gradient and use one factor of the elastic stress at the new time level. After solving for the velocity and pressure, we recover the deformation gradient.

For a constant wall temperature, we prove the positivity of the numerical temperature and derive a discrete free-energy identity. We also examine the effects of the mesh size and time step on the long-time behavior of the numerical solution.
\par\endgroup

\vspace{1em}

\noindent{\textbf{Notation}}. Throughout this paper, we use $a\lesssim b$ if $a\leq Cb$ for a universal constant $C>0${, and $C$ may change from line to line.} We denote the gradient operator $\na=\pa_{\bm{x}}$
where $\na_i=\pa_{\bm{x}_i}$. The symbol $\mathbb{F}^\top$ denotes the transpose matrix of $\mathbb{F}$. The Sobolev space $H^{k}=W^{k,2}, (k=0,1,2,\cdots).$ The space involving time $L^{p}([0,T],Z)$ denotes all the measurable functions $f:[0,T]\rightarrow Z$ with the norm $\|f\|_{L^{p}([0,T],Z)}:=\left(\int_{0}^{T}\|f(t)\|_{Z}^pdt\right)^{1/p}<\infty$, for $1\leq p<\infty.$ The space involving time $C([0,T],Z)$ denotes all the continuous functions $f:[0,T]\rightarrow Z$ with the norm $\|f\|_{C([0,T],Z)}:=\max\limits_{0\leq t\leq T}\|f(t)\|_{Z}<\infty.$

This paper is organized as follows. We derive the model in Section \ref{sec2}. In Section \ref{sec3}, we reformulate the original problem \eqref{1.1}--\eqref{1.2} and then establish the estimates for the linearized system in the case $d=3$, and thus completes the proof of the global well-posedness. As for the case $d=2$, the proofs are similar, so we omit it. In Section 4, we derive the finite volume scheme and establish a discrete energy identity. Section 5 contains the numerical experiments. Section 6 provides the conclusions and discusses the relationship between the continuous and discrete estimates and the behaviour observed in the numerical computations. Several auxiliary lemmas are collected in the Appendix.

\section{Derivation of models}\label{sec2}

\

In this section, we propose a direct method to derive a model to describe the non-isothermal dynamics of the incompressible viscoelastic fluids. The model derived here is thermodynamically consistent, that is to say, it satisfies the first and second laws of thermodynamics.
The elastic stress tensor is determined by using the second law of thermodynamics.

We begin with a fundamental system for incompressible viscoelastic fluids, which incorporates the incompressibility, the conservation laws of mass, momentum and energy, and the transport equations for the deformation gradient, that is,
\begin{align}\label{1.1'}
\begin{cases}
\rho_t+\diver(\rho\bm{u})=0,\\
(\rho\bm{u})_t+\diver(\rho\bm{u}\otimes\bm{u})=\diver\mathbb{T},\\
\mathcal{E}_t+\diver(\mathcal{E} \bm{u})=\diver(\mathbb{T}\cdot \bm{u})-\diver \bm J,\\
\mathbb{F}_t+\bm{u}\cdot \nabla \mathbb{F}=\nabla \bm{u}\mathbb{F},\\
\diver\bm{u}=0, \quad (\bm{x},t)\in \mathbb{R}^3\times\mathbb{R}^+,
\end{cases}
\end{align}
where the unknown variables $\rho=\rho(\bm{x},t)$, $\bm{u}=\bm u(\bm{x},t)$, and $\mathbb{F}=\mathbb{F}(\bm{x},t)$ denote the density, the velocity, and the deformation gradient, respectively. The internal energy per unit mass $e=e(\rho,\theta)$ is a smooth function of the density $\rho$ and the absolute temperature $\theta$. The elastic potential energy per unit mass is $W=W(\mathbb{F})$ depending only on the deformation gradient $\mathbb{F}$. Thus the total energy per unit volume is set by $\mathcal{E}=\tfrac{1}{2}\rho|\bm u|^2+\rho e+\rho W(\mathbb{F})$. The heat flux $\bm J$ is always assumed to satisfy Fourier's law:
\begin{align}\label{1.2'}
\bm J=-\kappa\nabla\theta,
\end{align}
where $\kappa>0$ is the thermal conductivity. The matrix $\mathbb{T}$ is the symmetric stress tensor for viscoelastic fluids.

For the incompressible viscoelastic fluids, the stress tensor $\mathbb{T}$ includes the pressure $p$ (Lagrange multiplier), the viscous stress tensor and the elastic stress tensor. So we can decompose $\mathbb{T}$ as
\begin{align}\label{1.3'}
\mathbb{T}=-p\mathbb{I}+\mathbb{T}_v+\mathbb{T}_e,
\end{align}
where $\mathbb{T}_v$ and $\mathbb{T}_e$ denote the viscous and elastic stress tensor, respectively, and $\mathbb{I}$ is the identity matrix. For simplicity, we assume that $\mathbb{T}_v$ satisfies Newton's law of viscosity, that is,
\begin{align}\label{1.4'}
\mathbb{T}_v=2\mu\mathcal{D}(\bm u),\quad \mathcal{D}(\bm u)=\tfrac{1}{2}(\nabla \bm u+(\nabla \bm u)^\top),
\end{align}
where $\mu>0$ is the shear viscosity coefficient. By \eqref{1.2'}--\eqref{1.4'} and $\diver \bm u=0$, the system \eqref{1.1'} is reduced to
\begin{align}\label{1.5'}
\begin{cases}
\rho_t+\bm u\cdot\na \rho=0,\\
\rho\bm u_t+\rho\bm u\cdot\na \bm u=-\nabla p+\mu\Delta \bm u+\diver \mathbb{T}_e,\\
\rho(e_t+\bm u\cdot\nabla e)=2\mu\mathcal{D}(\bm u):\mathcal{D}(\bm u)+(\mathbb{T}_e-\rho W_{\mathbb{F}}\mathbb{F}^\top):\nabla \bm u+\kappa\Delta\theta,\\
\mathbb{F}_t+\bm u\cdot \nabla \mathbb{F}=\nabla \bm u\mathbb{F},\\
\diver \bm u=0, \quad (\bm x,t)\in \mathbb{R}^3\times\mathbb{R}^+,
\end{cases}
\end{align}
which automatically satisfies the first law of thermodynamics. Next, we determine the internal energy $e$ and the elastic stress tensor $\mathbb{T}_e$ by using the second law of thermodynamics to obtain a closed system.

We introduce the entropy $S$ per unit mass. The entropy $S$ is determined by the fundamental thermodynamic relation (so-called the Gibbs' relation) \cite{Giga-Novotny2018,Feireisl-Novotny2009}:
\begin{align}\label{1.6'}
dS=\frac{1}{\theta}\big(de+p_{\rm th}d\big(\frac{1}{\rho}\big)\big),
\end{align}
where $p_{\rm th}$ is the thermodynamic pressure. Note that for incompressible fluids
\begin{align*}
p\neq p_{\rm th},
\end{align*}
while they are equal for compressible fluids, cf. \cite{Rajagopal2015}.
Then we can establish the entropy equation in the following proposition.

\begin{Proposition}\label{prop1-230923}
The system \eqref{1.5'} implies the entropy equation
\begin{align}\label{1.7'}
S_t+\bm u\cdot\na S-\diver(\tfrac{\kappa\nabla\theta}{\theta})=\tfrac{2\mu\mathcal{D}(\bm u):\mathcal{D}(\bm u)}{\theta}+\tfrac{\kappa|\nabla\theta|^2}{\theta^2}
+\tfrac{1}{\theta}(\mathbb{T}_e-\rho W_{\sss\mathbb{F}} \mathbb{F}^\top):\nabla \bm u,\quad(\bm{x},t)\in \mathbb{R}^3\times\mathbb{R}^+.
\end{align}
\end{Proposition}
\begin{proof}
Fix any volume element $V$. Multiplying $\eqref{1.5'}_1,\eqref{1.5'}_3$ by $(S-\tfrac{p_{\rm th}}{\rho\theta}),\frac{1}{\theta}$, respectively, and integrating them over $V$, by \eqref{1.6'} and $\diver \bm u=0$, we obtain
\begin{align*}
\int_{V}\left[S_t+ \bm u\cdot\na S-\diver(\tfrac{\kappa\nabla\theta}{\theta})\right]\,d\bm{x}=\int_{V}\left[\tfrac{2\mu\mathcal{D}(\bm u):\mathcal{D}(\bm u)}{\theta}+\tfrac{\kappa|\nabla\theta|^2}{\theta^2}\right]\,d\bm{x}+\int_{V}\frac{1}{\theta}(\mathbb{T}_e- \rho W_{\sss\mathbb{F}} \mathbb{F}^\top):\nabla \bm u\,d\bm{x},
\end{align*}
which implies \eqref{1.7'} due to the arbitrariness of $V$.
\begingroup\par
For $\rho\equiv1$, which is the case considered in this paper, the computation is as follows. From the Gibbs relation \eqref{1.6'}, by using $\diver\bm u=0$, we have
\begin{align}\label{rest:gibbs}
\theta S_t=e_t,\qquad \theta\,\bm u\cdot\nabla S=\bm u\cdot\nabla e.
\end{align}
Adding the two identities and using $\eqref{1.5'}_3$, we have
\begin{align}\label{rest:entropy}
\theta(S_t+\bm u\cdot\nabla S)=2\mu\mathcal D(\bm u):\mathcal D(\bm u)
+(\mathbb T_e-\rho W_{\sss\mathbb F}\mathbb F^\top):\nabla\bm u+\kappa\Delta\theta.
\end{align}
Note that
\begin{align}\label{rest:flux}
\frac{\kappa\Delta\theta}{\theta}=\diver\left(\frac{\kappa\nabla\theta}{\theta}\right)+\frac{\kappa|\nabla\theta|^2}{\theta^2}.
\end{align}
Then, dividing \eqref{rest:entropy} by $\theta$ and using \eqref{rest:flux}, we have
\begin{align*}
 S_t+\bm u\cdot\nabla S-\diver\left(\frac{\kappa\nabla\theta}{\theta}\right)
 =\frac{2\mu\mathcal D(\bm u):\mathcal D(\bm u)}{\theta}
 +\frac{\kappa|\nabla\theta|^2}{\theta^2}
 +\frac1\theta(\mathbb T_e-\rho W_{\sss\mathbb F}\mathbb F^\top):\nabla\bm u,
\end{align*}
which is \eqref{1.7'}. Hence, we complete the proof of Proposition \ref{prop1-230923}.
\par\endgroup

\end{proof}

Next, we give the relation between the internal energy $e$ and the elastic stress $\mathbb{T}_e$ by using the second law of thermodynamics.

\begin{Proposition}\label{prop2-230923}
The second law of thermodynamics implies that the elastic potential energy $W$ and elastic stress $\mathbb{T}_e$ in the system \eqref{1.5'} can be simply determined such that
\begin{align}\label{1.8'}
\int_{\mathbb{R}^3} \frac{1}{\theta}(\mathbb{T}_e-\rho W_{\mathbb{F}} \mathbb{F}^\top):\nabla \bm u\,d\bm{x}\ge0.
\end{align}
\end{Proposition}
\begin{proof}
Integrating \eqref{1.7'} in Proposition \ref{prop1-230923} over $\mathbb{R}^3$ by parts, we immediately obtain
\begin{align*}
\frac{d}{dt}\int_{\mathbb{R}^3}\rho S\,d\bm{x}&=\int_{\mathbb{R}^3}[\tfrac{2\mu\mathcal{D}(\bm u):\mathcal{D}(\bm u)}{\theta}+\tfrac{\kappa|\nabla\theta|^2}{\theta^2}]\,d\bm{x}
+\int_{\mathbb{R}^3} \frac{1}{\theta}(\mathbb{T}_e-\rho W_{\sss\mathbb{F}} \mathbb{F}^\top):\nabla \bm u\,d\bm{x}\\
&:=\triangle.
\end{align*}
The total entropy of the whole system is
\begin{align*}
\int_{\mathbb{R}^3}\rho S\,d\bm{x}.
\end{align*}
The second law of thermodynamics requires $\triangle\ge0$. This condition holds if the internal energy $e$ and the elastic stress $\mathbb{T}_e$ satisfy \eqref{1.8'}. This completes the proof of Proposition \ref{prop2-230923}.
\end{proof}

For simplicity, let
\begin{equation}\label{1.9'}
W(\mathbb{F})=\frac12 c^2|\mathbb{F}|^2,\qquad
\mathbb{T}_e=c^2\rho \mathbb{F}\mathbb{F}^\top+\alpha\theta\mathbb{I}.
\end{equation}
where $c>0$ is the speed of propagation of shear waves. Here the constant $\alpha\ge0$ characterizes the linear effect of temperature on the elastic stress. Substitution of \eqref{1.9'} gives the integral inequality \eqref{1.8'} in Proposition \ref{prop2-230923}.

Then, by \eqref{1.9'}, we deduce that the non-isothermal incompressible inhomogeneous viscoelastic model \eqref{1.5'} becomes
\begin{align}\label{2-230923}
\begin{cases}
\rho_t+\bm u\cdot\na \rho=0,\\
\bm u_t+\bm u\cdot\na \bm u+\nabla p-\alpha\na\theta=\mu\Delta \bm u+c^2\diver(\rho\mathbb{F}\mathbb{F}^\top),\\
\rho(e_t+\bm u\cdot\nabla e)=2\mu\mathcal{D}(\bm u):\mathcal{D}(\bm u)+\kappa\Delta\theta,\\
\mathbb{F}_t+\bm u\cdot \nabla\mathbb{F}=\nabla \bm u\mathbb{F},\\
\diver\bm u=0, \quad (\bm{x},t)\in \mathbb{R}^3\times\mathbb{R}^+,
\end{cases}
\end{align}
which satisfies the first and second law of thermodynamics.

We know that the incompressible fluid is homogeneous if its density $\rho$ is a constant. Moreover, the internal energy in physics has a simple form
\begin{align*}
e=c_v\theta,
\end{align*}
where $c_v>0$ is the specific heat capacity. Finally, we deduce from \eqref{2-230923} that the non-isothermal incompressible homogeneous (say $\rho\equiv 1$) viscoelastic system:
\begin{align*}
\begin{cases}
\diver\bm u=0,\\
\bm u_t+\bm u\cdot\na \bm u+\nabla p-\alpha\na\theta=\mu\Delta \bm u+c^2\diver(\mathbb{F}\mathbb{F}^\top),\\
c_v(\theta_t+\bm u\cdot\nabla\theta)=2\mu\mathcal{D}(\bm u):\mathcal{D}(\bm u)+\kappa\Delta\theta,\\
\mathbb{F}_t+\bm u\cdot \nabla\mathbb{F}=\nabla \bm u\mathbb{F}, \quad (\bm{x},t)\in \mathbb{R}^3\times\mathbb{R}^+.
\end{cases}
\end{align*}
\begingroup\par
Taking $\alpha=0$ and $c_v=1$ in the above system, we obtain the system \eqref{1.1} studied in this paper. Here $\alpha\nabla\theta$ is a stress produced by the temperature directly, and we omit this term in this paper since the equilibrium state $(\bm 0,\mathbb I,1)$ is preserved and the temperature perturbation considered here is small.

Before the a priori estimates, we give the energy identities of the system \eqref{1.1}, which reflect the dissipative structure used in the next section.
\begin{Proposition}\label{rest:energy}
Let $(\bm u,\mathbb F,\theta)$ be a smooth solution of \eqref{1.1}--\eqref{1.2} with $\bm u|_{\partial\Omega}=\bm0$ and $\theta|_{\partial\Omega}=1$. Then we have
\begin{align}\label{rest:mech}
\frac{d}{dt}\int_\Omega\left(\frac12|\bm u|^2+\frac12|\mathbb F-\mathbb I|^2\right)d\bm x+\mu\int_\Omega|\nabla\bm u|^2d\bm x=0,
\end{align}
and for $q=\theta-1$,
\begin{align}\label{rest:heat}
\frac12\frac{d}{dt}\int_\Omega q^2d\bm x+\kappa\int_\Omega|\nabla q|^2d\bm x
=\int_\Omega 2\mu q\,\mathcal D(\bm u):\mathcal D(\bm u)\,d\bm x.
\end{align}
\end{Proposition}
\begin{proof}
Multiplying the momentum equation by $\bm u$ and integrating the resulting identity over $\Omega$ by parts, since $\diver\bm u=0$ and $\bm u|_{\partial\Omega}=\bm0$, the convection term and the pressure term vanish, and we have
\begin{align*}
\frac12\frac{d}{dt}\int_\Omega|\bm u|^2d\bm x+\mu\int_\Omega|\nabla\bm u|^2d\bm x
=\int_\Omega\diver(\mathbb F\mathbb F^\top)\cdot\bm u\,d\bm x
=-\int_\Omega(\mathbb F\mathbb F^\top):\nabla\bm u\,d\bm x.
\end{align*}
Next, multiplying the equation of $\mathbb F$ by $\mathbb F$ and integrating over $\Omega$, by using $\diver\bm u=0$ and $\bm u|_{\partial\Omega}=\bm0$ again, we have
\begin{align*}
\frac12\frac{d}{dt}\int_\Omega|\mathbb F|^2d\bm x
=\int_\Omega(\nabla\bm u\,\mathbb F):\mathbb F\,d\bm x
=\int_\Omega(\mathbb F\mathbb F^\top):\nabla\bm u\,d\bm x.
\end{align*}
So the two terms of the elastic part cancel with each other, and noting that $\frac{d}{dt}|\mathbb F|^2=\frac{d}{dt}|\mathbb F-\mathbb I|^2$, we obtain \eqref{rest:mech}. For the temperature, multiplying the heat equation by $q$ and integrating over $\Omega$ by parts, the convection term vanishes because
\begin{align*}
\int_\Omega q\,\bm u\cdot\nabla q\,d\bm x=\frac12\int_\Omega\bm u\cdot\nabla q^2\,d\bm x=0,
\end{align*}
and the boundary term vanishes because $q|_{\partial\Omega}=0$. Then we get \eqref{rest:heat}. Hence, we complete the proof of Proposition \ref{rest:energy}.
\end{proof}
\begin{Remark}
By \eqref{rest:mech}, the mechanical energy is non-increasing. In \eqref{rest:heat}, the only source of the temperature perturbation is viscous heating. For small $\|q\|_{L^\infty}$, this term is controlled by $\mu\|\nabla\bm u\|_{L^2}^2$ and absorbed by the dissipation. This observation is used in Section 4. The elastic terms in \eqref{rest:mech} cancel in the continuous system. The corresponding cancellation in the discrete system depends on the time levels of the two factors in the elastic stress.
\end{Remark}
\par\endgroup

\section{Analytical results}\label{sec3}

In this section, we are devoted to proving the global existence, uniqueness and exponential decay of solutions to the problem \eqref{1.1}--\eqref{1.2}.

\subsection{Reformulation}
In the context of hydrodynamics, the motion of the fluid flow
is classically described by a flow map $\bm{x}(\bm{X},t)$, where $\bm X$ and $\bm x$ are the Lagrangian and Eulerian coordinates of the particle, respectively. Let $\bm{u}(\bm{x},t)$ be a given velocity field, the flow map $\bm{x}(\bm{X},t)$
is defined as a solution of the following ordinary differential equation:
\begin{align*}
\begin{cases}
\frac{d}{dt}\bm{x}(\bm{X},t)=\bm{u}(\bm{x}(\bm{X},t),t),\quad t>0,\\
\bm{x}(\bm{X},0)=\bm{X}.
\end{cases}
\end{align*}
Then the deformation gradient $\tilde{\mathbb{F}}$ is defined as
\begin{align*}
\tilde{\mathbb{F}}(\bm{X},t)=\frac{\partial \bm{x}(\bm{X},t)}{\partial \bm{X}}.
\end{align*}
When we consider it in the Eulerian coordinate, the deformation gradient $\mathbb{F}(\bm{x},t)$ will be defined as
\begin{align*}
\mathbb{F}(\bm{x}(\bm{X},t),t)=\tilde{\mathbb{F}}(\bm{X},t).
\end{align*}
Through applying the chain rule, we can obtain that the deformation gradient $\mathbb{F}(\bm{x},t)$ satisfies the following transport equation:
\begin{align*}
\mathbb{F}_t+\bm{u}\cdot\nabla \mathbb{F}=\nabla \bm{u}\mathbb{F}.
\end{align*}
We first reformulate system \eqref{1.1} and then state the main results.
Here, we use the following quantities:
\begin{align}\label{2.1'}
\mathbb{E}=\frac{\partial \bm{X}(t,\bm{x})}{\partial \bm{x}}=\mathbb{F}^{-1}, \mathbb{K}=\mathbb{E}-\mathbb{I},
\end{align}
The tensor $\mathbb{K}$ is curl free, i.e. $\nabla_{k}\mathbb{K}^{ij}=\nabla_{j}\mathbb{K}^{ik}$. Hence we can write $\mathbb{K}^{ij}=\nabla_{j}\bm{\varphi}^{i}$ with $\bm{\varphi}=\bm{X}-\bm{x}$. Since $\bm{u}|_{\partial\Omega}=\bm{0}$, we have $\bm{\varphi}|_{\partial\Omega}=\bm{0}$, and $\bm{\varphi}$ satisfies
\begin{align*}
\bm{\varphi}_{t}+\bm{u}=-\bm{u}\cdot\nabla\bm{\varphi}.
\end{align*}
Noticing that $\mathbb{E}=\mathbb{I}+\mathbb{K}, \mathbb{F}=(\mathbb{I}+\mathbb{K})^{-1}, \mathbb{E}^{ij}=\nabla_{j}\bm{X}^{i}$, we obtain $\mathbb{K}^{ij}=\nabla_{j}\bm{\varphi}^{i}=\nabla_{j}\bm{X}^{i}-\delta^{ij}$ directly,
and by Taylor's expansion, we have
\begin{align*}
\mathbb{F}=(\mathbb{I}+\mathbb{K})^{-1}=\mathbb{I}-\mathbb{K}+O(|\mathbb{K}|^2).
\end{align*}
From the fact that $\diver( \mathbb{F}^\top)(t)=\nabla_{j}( \mathbb{F}^{jk})=0$ for all $t\ge0$, we shall deduce that the $i-$th component of the vector $\diver(\mathbb{F}\mathbb{F}^\top)$ is
\begin{align*}
\nabla_{j}( \mathbb{F}^{ik}\mathbb{F}^{jk})&=\mathbb{F}^{ik}\nabla_{j} \mathbb{F}^{jk}+ \mathbb{F}^{jk}\nabla_{j}\mathbb{F}^{ik}=\mathbb{F}^{jk}\nabla_{j}\mathbb{F}^{ik}\nonumber\\
 &=(\delta^{jk}-\mathbb{K}^{jk}+O(|\mathbb{K}|^2))\nabla_{j}(\delta^{ik}-\mathbb{K}^{ik}+O(|\mathbb{K}|^2))\nonumber\\
 &=-\nabla_{k}\mathbb{K}^{ik}+O(|\mathbb{K}|)\nabla O(|\mathbb{K}|)\nonumber\\
 &=-\Delta\bm{\varphi}^{i}+O(|\nabla\bm{\varphi}|)\nabla O(|\nabla\bm{\varphi}|).
\end{align*}
Through the fact $\det \mathbb{F}=1$ for all $t\ge0$ in \cite{Lin-Zhang2008},
we shall have
\begin{align*}
1=\det \mathbb{F}^{-1}=\det (\nabla\bm{\varphi}+\mathbb{I})=\nabla\cdot\bm{\varphi}+O(|\nabla\bm{\varphi}|^2)+1.
\end{align*}
Next, we define the material derivative
\begin{align*}
\frac{D}{Dt}:=\partial_{t}+\bm{u}\cdot\nabla .
\end{align*}
Taking the divergence of both sides of $\eqref{2.5}_{2}$ gives
\begin{align*}
\frac{D(\diver\bm{\varphi})}{Dt}=-\tr(\nabla \bm{u}\nabla\bm{\varphi})=-(\nabla \bm{u})^\top:\nabla\bm{\varphi}.
\end{align*}
Taking $q=\theta-1$, we can rewrite (\ref{1.1}) into the linearized form as
\begin{align}\label{2.5}
\begin{cases}
L_1:=\bm{u}_{t}-\mu\Delta \bm{u}+\Delta\bm{\varphi}+\nabla p=R_1,\\
L_2:=\bm{\varphi}_t+\bm{u}=R_2,\\
L_3:=q_{t}-\kappa\Delta q=R_3,\\
\diver  \bm{u}=0,
\end{cases}
\end{align}
with the initial and boundary conditions
\begin{align*}
\begin{cases}
(\bm{u}, \bm{\varphi}, q)(\bm{x},t)|_{t=0}=(\bm{u}_0, \bm{\varphi}_0, q_0)(\bm{x}), & \bm{x}\in\Omega,\\
\bm{u}|_{\partial\Omega}=\bm{\varphi}|_{\partial\Omega}=\bm{0}, & t>0,\\
q|_{\partial\Omega}=0, & t>0.
\end{cases}
\end{align*}
In the above, we define
\begin{align*}
\begin{cases}
R_1:=-\bm{u}\cdot\nabla \bm{u}+O(|\nabla\bm{\varphi}|)\nabla O(|\nabla\bm{\varphi}|),\\
R_2:=-\bm{u}\cdot\nabla \bm{\varphi},\\
R_3:=-\bm{u}\cdot\nabla q+2\mu\mathcal{D}(\bm{u}):\mathcal{D}(\bm{u}).
\end{cases}
\end{align*}
It follows that
\begin{align}\label{R_1}
R_1\sim \bm{u}\cdot\na \bm{u}+\na\bm{\varphi}\na^2\bm{\varphi};
\end{align}
\begin{align}\label{R_3}
R_3\sim \bm{u}\cdot\na q+\na \bm{u}\na \bm{u}.
\end{align}
\begingroup\par
In what follows, we use the boundary condition $q|_{\partial\Omega}=0$, for which $q_t|_{\partial\Omega}=0$ and we can use Poincar\'e's inequality to $q_t$ directly.
\par\endgroup

\subsection{Energy estimates for the 3D case}\label{subsec3.2}
To obtain the global well-posedness of \eqref{1.1}--\eqref{1.2}, we derive a priori estimates. Note that
\begin{align}\label{special}
\mathbb{F}-\mathbb{I}=-\na\bm{\varphi}+O(|\na\bm{\varphi}|^2),
\end{align}
which has been derived in Section 2. It suffices to derive the energy estimates of solutions $(\bm{u},q,\na\bm{\varphi})$ to the linearized system \eqref{2.5}.
\begin{Lemma}\label{le3.1}
Suppose that
\begin{align*}
\sup_{0\leq t\leq T}\|(\bm{u},q,\na\bm{\varphi})\|_{H^2}\leq\epsilon\ll1.
\end{align*}
It holds that
\begin{align}\label{3.1}
\frac{d}{dt}\left\|(\bm{u},q,\na\bm{\varphi})\right\|_{L^2}^2+\left\|\nabla (\bm{u},q)\right\|_{L^2}^2\lesssim \epsilon\|\na\bm{\varphi}\|_{H^1}^2.
\end{align}
\end{Lemma}
\begin{proof}
Integrating the resulting identity $\bm{u}\cdot(L_1-R_1)-\Delta\bm{\varphi}\cdot(L_2-R_2)+q(L_3-R_3)=0$ over $\Omega$, integrating by parts and using $\bm{u}|_{\partial\Omega}=\bm{\varphi}|_{\partial\Omega}=\bm0$ and $q|_{\partial\Omega}=0$, by H\"{o}lder's inequality, Poincar\'{e}'s inequality and Lemma \ref{le5.3}, we obtain
\begin{align*}
 \frac{1}{2}&\frac{d}{dt}\left(\int_{\Omega}(|\bm{u}|^2+|q|^2+|\nabla\bm{\varphi}|^2)d\bm{x}\right)
 +\int_{\Omega}\left(\mu|\nabla \bm{u}|^2+\kappa|\nabla q|^2\right)\,d\bm{x}\nonumber\\
 &=\int_{\Omega}(R_1\cdot \bm{u}-R_2\cdot\Delta\bm{\varphi}+R_3\,q) d\bm{x}\nonumber\\
 &\lesssim\|\bm{u}\|_{L^3}\|\nabla \bm{u}\|_{L^2}\|\bm{u}\|_{L^6}+\|\nabla\bm{\varphi}\|_{L^3}\|\nabla^2\bm{\varphi}\|_{L^2}\|\bm{u}\|_{L^6}+\|\nabla\bm{\varphi}\|_{L^3}\|\Delta\bm{\varphi}\|_{L^2}\|\bm{u}\|_{L^6}\nonumber\\
 &\quad
 +\|\bm{u}\|_{L^3}\|\nabla q\|_{L^2}\|q\|_{L^6}
 +\|\nabla \bm{u}\|_{L^3}\|\nabla \bm{u}\|_{L^2}\|q\|_{L^6}\nonumber\\
 &\lesssim
 \epsilon(\|\nabla (\bm{u}, q)\|_{L^2}^2+\|\nabla\bm{\varphi}\|_{H^1}^2).
\end{align*}
Hence, we complete the proof of Lemma \ref{le3.1}.
\end{proof}

\begin{Lemma}\label{le3.2}
Suppose that
\begin{align*}
\sup_{0\leq t\leq T}\|(\bm{u}, q, \nabla\bm{\varphi})\|_{H^2}\leq\epsilon\ll1.
\end{align*}
It holds that
\begin{align}\label{3.9}
\frac{d}{dt}\left\|(\bm{u}_{t}, q_{t}, \nabla\bm{\varphi}_{t})\right\|_{L^2}^2+\left\|\nabla (\bm{u}_{t},q_{t})\right\|_{L^2}^2\lesssim \epsilon\|\nabla \bm{u}\|_{H^1}^2.
\end{align}
\end{Lemma}
\begin{proof}
We integrate $\bm{u}_{t}\cdot(\pa_tL_{1}-\pa_tR_{1})-\Delta\bm{\varphi}_{t}\cdot(\pa_tL_{2}-\pa_tR_{2})
+q_{t}\,(\pa_tL_{3}-\pa_tR_{3})=0$ over $\Omega$ to obtain
\begin{align}\label{3.10}
 \frac{1}{2}&\frac{d}{dt}\left(\int_{\Omega}(|\bm{u}_{t}|^2+|q_{t}|^2+|\nabla\bm{\varphi}_{t}|^2)\,d\bm{x}\right)
 +\int_{\Omega}\left(\mu|\nabla \bm{u}_{t}|^2+\kappa|\nabla q_{t}|^2\right)d\bm{x}\nonumber\\
 &=\int_{\Omega}\left(\pa_tR_{1}\cdot \bm{u}_{t}-\pa_tR_{2}\cdot\Delta\bm{\varphi}_{t}+\pa_tR_{3}\,q_{t}\right)d\bm{x},
\end{align}
by using the facts $\bm{u}_{t}|_{\partial\Omega}=\bm{\varphi}_{t}|_{\partial\Omega}=\bm0$ and $q_{t}|_{\partial\Omega}=0$.
Since $\sup_{0\leq t\leq T}\|(\bm{u}, q, \nabla\bm{\varphi})\|_{H^2}\leq\epsilon\ll1$, by some straightforward calculations, we easily deduce from \eqref{2.5} that
\begin{align}\label{e1}
\begin{cases}
\|\na\bm{\varphi}_t\|_{L^2}\leq \|\nabla \bm{u}\|_{L^2};\\
\|\na^2\bm{\varphi}_t\|_{L^2}\leq \|\nabla^2 \bm{u}\|_{L^2};\\
{\|\bm u_t\|_{L^2}+\|q_t\|_{L^2}\lesssim\epsilon.}
\end{cases}
\end{align}
Note that
\begin{align}\label{e2}
\begin{cases}
\pa_tR_1\sim \bm{u}_t\cdot\na \bm{u}+\bm{u}\cdot\na \bm{u}_t+\na\bm{\varphi}_t\na^2\bm{\varphi}+\na\bm{\varphi}\na^2\bm{\varphi}_t
;\\
\pa_tR_2\sim \bm{u}_t\cdot\na \bm{\varphi}+\bm{u}\cdot\na \bm{\varphi}_t;\\
\pa_tR_3\sim \bm{u}_t\cdot\na q+\bm{u}\cdot\na q_t+\nabla \bm{u}_t\cdot\na \bm{u}.
\end{cases}
\end{align}
Then, by \eqref{e1}--\eqref{e2},  we can use H\"{o}lder's inequality, Poincar\'{e}'s inequality and Sobolev embedding theorem to bound the right-hand side of \eqref{3.10} by $\epsilon(\|\nabla \bm{u}\|_{H^1}^2+\|\nabla (\bm{u}_{t},q_t)\|_{L^2}^2)$.
\begingroup\par
For the terms from $\partial_t R_1$, we have
\begin{align*}
\int_\Omega|\bm u_t\cdot\nabla\bm u\,\bm u_t|&\lesssim\|\bm u_t\|_{L^3}\|\nabla\bm u\|_{L^2}\|\bm u_t\|_{L^6}\lesssim\epsilon\|\nabla\bm u_t\|_{L^2}^2,\\
\int_\Omega|\bm u\cdot\nabla\bm u_t\,\bm u_t|&\lesssim\|\bm u\|_{L^\infty}\|\nabla\bm u_t\|_{L^2}\|\bm u_t\|_{L^2}\lesssim\epsilon\|\nabla\bm u_t\|_{L^2}^2,\\
\int_\Omega|\nabla\bm\varphi_t\,\nabla^2\bm\varphi\,\bm u_t|&\lesssim\|\nabla\bm\varphi_t\|_{L^3}\|\nabla^2\bm\varphi\|_{L^2}\|\bm u_t\|_{L^6}\lesssim\epsilon\|\nabla\bm u\|_{H^1}\|\nabla\bm u_t\|_{L^2},\\
\int_\Omega|\nabla\bm\varphi\,\nabla^2\bm\varphi_t\,\bm u_t|&\lesssim\|\nabla\bm\varphi\|_{L^\infty}\|\nabla^2\bm\varphi_t\|_{L^2}\|\bm u_t\|_{L^2}\lesssim\epsilon\|\nabla\bm u\|_{H^1}^2.
\end{align*}
Similarly, the terms from $\partial_t R_2$ and $\partial_t R_3$ satisfy
\begin{align*}
\int_\Omega|\bm u_t\cdot\nabla\bm\varphi\,\Delta\bm\varphi_t|&\lesssim\|\bm u_t\|_{L^6}\|\nabla\bm\varphi\|_{L^3}\|\nabla^2\bm\varphi_t\|_{L^2}\lesssim\epsilon\|\nabla\bm u_t\|_{L^2}\|\nabla\bm u\|_{H^1},\\
\int_\Omega|\bm u\cdot\nabla\bm\varphi_t\,\Delta\bm\varphi_t|&\lesssim\|\bm u\|_{L^\infty}\|\nabla\bm\varphi_t\|_{L^2}\|\nabla^2\bm\varphi_t\|_{L^2}\lesssim\epsilon\|\nabla\bm u\|_{H^1}^2,\\
\int_\Omega|\bm u_t\cdot\nabla q\,q_t|&\lesssim\|\bm u_t\|_{L^6}\|\nabla q\|_{L^3}\|q_t\|_{L^6}\lesssim\epsilon\|\nabla\bm u_t\|_{L^2}\|\nabla q_t\|_{L^2},\\
\int_\Omega|\bm u\cdot\nabla q_t\,q_t|&\lesssim\|\bm u\|_{L^\infty}\|\nabla q_t\|_{L^2}\|q_t\|_{L^2}\lesssim\epsilon\|\nabla q_t\|_{L^2}^2,\\
\int_\Omega|\nabla\bm u_t\cdot\nabla\bm u\,q_t|&\lesssim\|\nabla\bm u_t\|_{L^3}\|\nabla\bm u\|_{L^2}\|q_t\|_{L^6}\lesssim\epsilon\|\nabla\bm u_t\|_{L^2}^2.
\end{align*}
Therefore, we obtain \eqref{3.9}, and hence complete the proof of Lemma \ref{le3.2}.
\par\endgroup

\end{proof}

\begin{Lemma}\label{le3.3}
Suppose that
\begin{align*}
\sup_{0\leq t\leq T}\|(\bm{u}, q, \nabla\bm{\varphi})\|_{H^2}\leq\epsilon\ll1.
\end{align*}
It holds that
\begin{align}
\|\nabla\bm{\varphi}\|_{L^2}^2&\lesssim\|\nabla (\bm{u},\bm{u}_{t})\|_{L^2}^2+\epsilon(\|\nabla^2 \bm{u}\|_{L^{2}}^2+\|\nabla^2 \bm{\varphi}\|_{H^{1}}^2).\label{3.17}
\end{align}
\end{Lemma}
\begin{proof}
Note, the equation $\eqref{2.5}_{1}$ can be rewritten in the form as following:
\begin{align*}
\begin{cases}
\diver (\bm{u}-\frac{\bm{\varphi}}{\mu})=-\frac{1}{\mu}\diver\bm{\varphi}=-\frac{1}{\mu}O(|\nabla\bm{\varphi}|^2),\\
-\mu\Delta(\bm{u}-\frac{\bm{\varphi}}{\mu})+\nabla p=-\bm{u}_{t}-\bm{u}\cdot\nabla \bm{u}+O(|\nabla\bm{\varphi}|)\nabla O(|\nabla\bm{\varphi}|),\\
\bm{u}|_{\partial\Omega}=\bm{\varphi}|_{\partial\Omega}=\bm{0}.
\end{cases}
\end{align*}
Hence we can deduce from Lemma \ref{le5.4} directly that
\begin{align}\label{pressure}
\left\|\nabla^2(\bm{u}-\frac{\bm{\varphi}}{\mu})\right\|_{H^{1}}^2+\|\nabla p\|_{H^{1}}^2&\lesssim \|\bm{u}_{t}\|_{H^{1}}^2+\|\bm{u}\cdot\nabla \bm{u}\|_{H^1}^2+\|O(|\nabla\bm{\varphi}|^2)\|_{H^2}^2
+\|O(|\nabla\bm{\varphi}|)\nabla O(|\nabla\bm{\varphi}|)\|_{H^1}^2\nonumber\\
&\lesssim \|\nabla \bm{u}_{t}\|_{L^{2}}^2
+\epsilon(\|\nabla \bm{u}\|_{H^{1}}^2+\|\nabla \bm{\varphi}\|_{H^{2}}^2).
\end{align}
Multiplying $\eqref{2.5}_{1}$ by $\bm{\varphi}$ and integrating the resulting identity over $\Omega$ by parts, by using H\"{o}lder's and Cauchy's inequalities, Poincar\'{e}'s inequality, Sobolev embedding theorem  and \eqref{pressure}, we can obtain
\begin{align*}
\int_{\Omega}|\nabla\bm{\varphi}|^2d\bm{x}
&\lesssim\|\nabla(\bm{u},\bm{u}_{t},p)\|_{L^2}^2+\|\bm{u}\|_{L^3}\|\nabla \bm{u}\|_{L^2}\|\bm{\varphi}\|_{L^6}+\|\nabla^2\bm{\varphi}\|_{L^3}\|\nabla \bm{\varphi}\|_{L^2}\|\bm{\varphi}\|_{L^6}\nonumber\\
&\lesssim\|\nabla(\bm{u},\bm{u}_{t})\|_{L^2}^2+\epsilon(\|\nabla \bm{u}\|_{H^{1}}^2+\|\nabla \bm{\varphi}\|_{H^{2}}^2),\quad { (d=2)}
\end{align*}
with
\begin{align*}
\|\bm{\varphi}\|_{L^6}\lesssim \|\nabla\bm{\varphi}\|_{L^2}+\|\bm{\varphi}\|_{L^2}\lesssim \|\nabla\bm{\varphi}\|_{L^2};\\
\|\bm{u}\|_{L^3}\lesssim \|\bm{u}\|_{H^1}\lesssim \|\nabla \bm{u}\|_{L^2}.
\end{align*}
So, we obtain \eqref{3.17}{, and hence complete the proof of Lemma \ref{le3.3}.}
\end{proof}

\begin{Lemma}\label{le3.4}
Suppose that
\begin{align*}
\sup_{0\leq t\leq T}\|(\bm{u}, q, \nabla\bm{\varphi})\|_{H^2}\leq\epsilon\ll1.
\end{align*}
It holds that
\begin{align}\label{3.21}
&\frac{d}{dt}\|(\nabla \bm{u}, \nabla q)\|_{L^2}^2+\|(\bm{u}_{t},\nabla^2 q)\|_{L^2}^2\lesssim\|\nabla (\bm{u}_{t},\bm{\varphi})\|_{L^2}^2+\epsilon(\|\nabla^2\bm{\varphi}\|_{L^2}^2+\|\nabla \bm{u}\|_{H^1}^2);
\end{align}
\begin{align}\label{3pressure}
\|\nabla^3 q\|_{L^2}^2 \lesssim\| \nabla (q,q_t)\|_{L^2}^2+\epsilon\|\nabla(\bm{u},q)\|_{H^{2}}^2,
\end{align}
\end{Lemma}
\begin{proof}
Integrating the resulting identity $\bm{u}_{t}\,\cdot\,(L_1-R_1)-\Delta q\,(L_3-R_3)=0$ over $\Omega$, by \eqref{R_1}-\eqref{R_3}, H\"{o}lder's inequality, Poincar\'{e}'s inequality and Sobolev embedding theorem, we easily obtain
\begin{align}\label{3.22}
&\frac{1}{2}\frac{d}{dt}\int_{\Omega}\left(\mu|\nabla \bm{u}|^2+|\nabla q|^2\right) d\bm{x}+\int_{\Omega}\left(|\bm{u}_{t}|^2+\kappa|\Delta q|^2\right)d\bm{x}\nonumber\\
&=\int_{\Omega}\left(-\bm{u}_{t}\cdot \Delta\bm{\varphi}+\bm{u}_{t}\cdot R_1-R_3\,\Delta q\right)d\bm{x}\nonumber\\
&\lesssim\|\nabla \bm{u}_{t}\|_{L^2}\|\nabla\bm{\varphi}\|_{L^2}+\|\bm{u}\|_{L^6}\|\nabla \bm{u}\|_{L^3}\|\bm{u}_t\|_{L^2}+\|\nabla\bm{\varphi}\|_{L^6}\|\nabla^2\bm{\varphi}\|_{L^3}\|\bm{u}_t\|_{L^2}\nonumber\\
&\quad
+\|\bm{u}\|_{L^6}\|\nabla q\|_{L^3}\|\Delta q\|_{L^2}+\|\nabla \bm{u}\|_{L^6}\|\nabla \bm{u}\|_{L^3}\|\Delta q\|_{L^2}\nonumber\\
&\lesssim\|\nabla (\bm{u}_{t},\bm{\varphi})\|_{L^2}^2+\epsilon(\|\nabla (\bm{u},\bm{\varphi})\|_{H^1}^2+\|\Delta q\|_{L^2}^2).
\end{align}
Note that
\begin{align}\label{3.24}
\int_{\Omega}|\na^2q|^2d\bm{x}\lesssim\int_{\Omega}|\De q|^2d\bm{x}+\|\na q\|_{L^2}^2.
\end{align}
Plugging \eqref{3.24} into \eqref{3.22}, by Cauchy's inequality, we deduce \eqref{3.21}.
Then, by integrating the resulting identity $-\nabla\Delta q\,\nabla(L_3-R_3)=0$ over $\Omega$, we obtain
\begin{align*}
\|\nabla\Delta q\|_{L^2}^2&\lesssim \| \nabla q_t\|_{L^2}^2+\|\nabla R_3\|_{L^2}^2\lesssim\| \nabla q_t\|_{L^2}^2+\epsilon\|\nabla(\bm{u},q)\|_{H^{2}}^2.
\end{align*}
Together with $\|\nabla^3 q\|_{L^2}^2\lesssim\|\nabla\Delta q\|_{L^2}^2+\|\nabla q\|_{L^2}^2,$ we get \eqref{3pressure}{, and hence complete the proof of Lemma \ref{le3.4}.}
\end{proof}

\begin{Lemma}\label{le3.10}
Suppose that
\begin{align*}
\sup_{0\leq t\leq T}\|(\bm{u}, q, \nabla\bm{\varphi})\|_{H^2}\leq\epsilon\ll1.
\end{align*}
There
holds
\begin{align}
&\frac{d}{dt}\|\nabla^2\bm{\varphi} \|_{L^2}^2+\|\nabla^2(\bm{u},\bm{\varphi})\|_{L^2}^2
\lesssim  \|\nabla \bm{u}_{t}\|_{L^{2}}^2
+\epsilon(\|\nabla \bm{u}\|_{H^{1}}^2+\|\nabla \bm{\varphi}\|_{H^{2}}^2);\label{3.18'}\\
&\frac{d}{dt}\|\nabla^3\bm{\varphi}\|_{L^2}^2+\|\nabla^3(\bm{u},\bm{\varphi})\|_{L^2}^2\lesssim \|\nabla \bm{u}_{t}\|_{L^{2}}^2
+\epsilon\|\nabla (\bm{u},\bm{\varphi})\|_{H^{2}}^2.\label{3.19'}
\end{align}
\end{Lemma}
\begin{proof}
First, we can establish the following estimates:
\begin{align}
\frac{d}{dt}\|\nabla^2\bm{\varphi} \|_{L^2}^2+\|\nabla^2\bm{\varphi}\|_{L^2}^2&\lesssim\epsilon\|\nabla \bm{u}\|_{H^1}^2+\left\|\nabla^2(\bm{u}-\frac{\bm{\varphi}}{\mu})\right\|_{L^2}^2;\label{3.18}\\
\frac{d}{dt}\|\nabla^3\bm{\varphi}\|_{L^2}^2+\|\nabla^3\bm{\varphi}\|_{L^2}^2&\lesssim\epsilon\|\nabla \bm{u}\|_{H^2}^2+\left\|\nabla^3(\bm{u}-\frac{\bm{\varphi}}{\mu})\right\|_{L^2}^2.\label{3.19}
\end{align}
Applying $\nabla^2$ to $\eqref{2.5}_{2}$, multiplying it by $\nabla^2\bm{\varphi}$ and integrating over $\Omega$, we have
\begin{align*}
\frac{1}{2}&\frac{d}{dt}\int_{\Omega}|\nabla^2\bm{\varphi}|^2 d\bm{x}+\frac{1}{\mu}\int_{\Omega}|\nabla^2\bm{\varphi}|^2 d\bm{x}\\
&=-\int_{\Omega}\nabla^2(\bm{u}-\frac{\bm{\varphi}}{\mu})\cdot\nabla^2\bm{\varphi} d\bm{x}-\int_{\Omega}\nabla^2(\bm{u}\cdot\nabla\bm{\varphi})\cdot\nabla^2\bm{\varphi} d\bm{x}\\
&\lesssim\left\|\nabla^2(\bm{u}-\frac{\bm{\varphi}}{\mu})\right\|_{L^2}\|\nabla^2\bm{\varphi}\|_{L^2}+\|\nabla\bm{\varphi}\|_{L^\infty}
\|\nabla^2\bm{u}\|_{L^2}\|\nabla^2\bm{\varphi}\|_{L^2}\nonumber\\
&\quad+\|\bm{u}\|_{L^\infty}\|\nabla^3\bm{\varphi}\|_{L^2}\|\nabla^2\bm{\varphi}\|_{L^2}\nonumber\\
&\lesssim\epsilon(\|\na^2\bm{\varphi}\|_{L^2}^2+\|\nabla \bm{u}\|_{H^1}^2)+\left\|\nabla^2(\bm{u}-\frac{\bm{\varphi}}{\mu})\right\|_{L^2}^2.
\end{align*}
\begingroup\par
The term produced by the convection can be estimated as
\begin{align*}
\int_\Omega\nabla^2(\bm u\cdot\nabla\bm\varphi)\cdot\nabla^2\bm\varphi
&\lesssim\|\nabla\bm\varphi\|_{L^\infty}\|\nabla^2\bm u\|_{L^2}\|\nabla^2\bm\varphi\|_{L^2}
+\|\bm u\|_{L^\infty}\|\nabla^3\bm\varphi\|_{L^2}\|\nabla^2\bm\varphi\|_{L^2}\\
&\lesssim\epsilon\left(\|\nabla^2\bm\varphi\|_{L^2}^2+\|\nabla\bm u\|_{H^1}^2\right).
\end{align*}
\par\endgroup

Therefore, we obtain \eqref{3.18}. Similarly we can prove \eqref{3.19}. Next, plugging $\eqref{3.18}\times\tilde{\epsilon}$ ($\tilde{\epsilon}>0$ small) into \eqref{pressure}, we obtain \eqref{3.18'}. Similarly, we can deduce \eqref{3.19'} from \eqref{3.19} and \eqref{pressure}. {Hence, we complete the proof of Lemma \ref{le3.10}.}
\end{proof}

\begin{Lemma}\label{le3.11}
Suppose that
\begin{align*}
\sup_{0\leq t\leq T}\|(\bm{u}, q, \nabla\bm{\varphi})\|_{H^2}\leq\epsilon\ll1.
\end{align*}
There
holds
\begin{align}
&\frac{d}{dt}\|(\nabla q_t,\Delta q)\|_{L^2}^2+\|(\nabla q_t,\Delta q_t)\|_{L^2}^2\lesssim \epsilon\|(\nabla \bm{u},\nabla \bm{u}_t)\|_{H^{1}}^2;\label{3.18''''}\\
&\frac{d}{dt}\|\nabla \bm{u}_t \|_{L^2}^2+\| \bm{u}_{tt} \|_{L^2}^2
\lesssim  \|\nabla^2 \bm{u}\|_{L^{2}}^2
+\epsilon\|(\nabla \bm{u},\nabla \bm{u}_t)\|_{L^2}^2;\label{3.18''}\\
&\frac{d}{dt}\|(\Delta \bm{u} ,\nabla \bm{u}_t) \|_{L^2}^2+\|\Delta \bm{u}_t\|_{L^2}^2
\lesssim  \|(\bm{u}_{tt},\nabla \bm{u},\nabla \bm{u}_t)\|_{L^2}^2.\label{3.18'''}
\end{align}
\end{Lemma}
\begin{proof}
First, integrating the resulting identity $(\partial_tR_3+R_3)\,(-\Delta q_t)=0$ over $\Omega$, we have
\begin{align*}
&\frac{1}{2}\frac{d}{dt}(\kappa\|\Delta q\|_{L^2}^2+\|\nabla q_t\|_{L^2}^2)+\kappa\|\Delta q_t\|_{L^2}^2+\|\nabla q_t\|_{L^2}^2=\int_\Omega(R_3+\partial_tR_3)\,(-\Delta q_t)d\bm{x}
\\
\lesssim&(\|\bm{u}_t\|_{L^6}\|\nabla q\|_{L^3}+\|\bm{u}\|_{L^\infty}\|\nabla q_t\|_{L^2}+\|\nabla \bm{u}_t\|_{L^6}\|\nabla \bm{u}\|_{L^3})\|\Delta q_t\|_{L^2}
\\
&+(\|\bm{u}\|_{L^6}\|\nabla q\|_{L^3}+\|\nabla \bm{u}\|_{L^6}\|\nabla \bm{u}\|_{L^3})\|\Delta q_t\|_{L^2}\\
\lesssim& \epsilon(\|\nabla q_t\|_{L^{2}}^2+\|\nabla \bm{u}_t\|_{H^{1}}^2+\|\Delta q_t\|_{L^2}^2+\|\nabla \bm{u}\|_{H^{1}}^2).
\end{align*}
Hence, we obtain \eqref{3.18''''}.
Next, by taking $\partial_t$ and $\Delta$ on both sides of $\eqref{2.5}_1$ and $\eqref{2.5}_2$, respectively, and then
 integrating the resulting identity $[\partial_t(L_1-R_1)-\Delta(L_2-R_2)]\cdot \bm{u}_{tt}=0$ over $\Omega$, we get
  \begin{align*}
&\mu\frac{d}{dt}\|\nabla \bm{u}_t\|_{L^2}^2+\| \bm{u}_{tt}\|_{L^2}^2\nonumber\\
=&\int_\Omega [\Delta \bm{u}\cdot \bm{u}_{tt}+ p_t\cdot (\nabla\cdot \bm{u}_{tt})]d\bm{x}+\int_\Omega[\partial_t(-\bm{u}\cdot\nabla \bm{u}+O(|\nabla\bm{\varphi}|)\nabla O(|\nabla\bm{\varphi}|))+\Delta(\bm{u}\cdot\nabla\bm{\varphi})]\cdot \bm{u}_{tt}d\bm{x}\nonumber\\
\lesssim& \|\nabla^2 \bm{u}\|_{L^2}^2+\| \bm{u}_t\|_{L^6}\|\nabla \bm{u}\|_{L^3}\| \bm{u}_{tt}\|_{L^2}+\| \bm{u}\|_{L^\infty}\|\nabla \bm{u}_t\|_{L^2}\| \bm{u}_{tt}\|_{L^2}
+\| \nabla \bm{\varphi}_t\|_{L^6}\|\nabla^2 \bm{\varphi}\|_{L^3}\| \bm{u}_{tt}\|_{L^2}\nonumber\\
&+\| \nabla\bm{\varphi}\|_{L^\infty}\|\nabla^2 \bm{\varphi}_t\|_{L^2}\| \bm{u}_{tt}\|_{L^2}
+\| \nabla\bm{\varphi}\|_{L^\infty}\|\nabla^2 \bm{u}\|_{L^2}\| \bm{u}_{tt}\|_{L^2}+\| \bm{u}\|_{L^\infty}\|\nabla^3 \bm{\varphi}\|_{L^2}\| \bm{u}_{tt}\|_{L^2}\nonumber\\
&
+\| \nabla^2 \bm{\varphi}\|_{L^6}\|\nabla \bm{u}\|_{L^3}\| \bm{u}_{tt}\|_{L^2}\nonumber\\
\lesssim& \|\nabla^2 \bm{u}\|_{L^2}^2+\epsilon\|(\nabla \bm{u},\nabla \bm{u}_t)\|_{L^2}^2.
 \end{align*}
 Thus, we have \eqref{3.18''}.
 Finally, by taking $\partial_t$ and $\Delta$ on both sides of $\eqref{2.5}_1$ and $\eqref{2.5}_2$, respectively, and then
 integrating the resulting identity $[\partial_t(L_1-R_1)-\Delta(L_2-R_2)]\cdot(-\Delta \bm{u}_t)=0$ over $\Omega$, we get
 \begin{align}\label{highorderu}
&\frac{d}{dt}(\|\nabla \bm{u}_t\|_{L^2}^2+\|\Delta \bm{u}\|_{L^2}^2)+\mu\| \Delta \bm{u}_{t}\|_{L^2}^2\nonumber\\
&=\int_\Omega\left\{\nabla p_t\cdot\Delta \bm{u}_t+[\partial_t(-\bm{u}\cdot\nabla \bm{u}+O(|\nabla\bm{\varphi}|)\nabla O(|\nabla\bm{\varphi}|))+\Delta(\bm{u}\cdot\nabla\bm{\varphi})]\cdot(-\Delta \bm{u}_t)\right\}d\bm{x}
\nonumber\\
&\lesssim\|\nabla p_t\|_{L^2}^2+\epsilon\|(\nabla \bm{u},\nabla \bm{u}_t)\|_{L^2}^2.
 \end{align}
Moreover, $\nabla p_t$ satisfies
\begin{align*}
\begin{cases}
\nabla\cdot (\bm{u}_t-\frac{\bm{\varphi}_t}{\mu})=0,\\
-\mu\Delta(\bm{u}_t-\bm{\varphi}_t)+\nabla p_t=-\bm{u}_{tt}-\partial_t[\bm{u}\cdot\nabla \bm{u}+O(|\nabla\bm{\varphi}|)\nabla O(|\nabla\bm{\varphi}|)],\\
\bm{u}|_{\partial\Omega}=\bm{u}_t|_{\partial\Omega}=\bm{0},\\
\bm{\varphi}|_{\partial\Omega}=\bm{\varphi}_t|_{\partial\Omega}=\bm0.
\end{cases}
\end{align*}
Hence we can deduce from Lemma \ref{le5.4} directly that
\begin{align}\label{highorderp}
\|\nabla p_t\|_{L^2}^2\lesssim\|\bm{u}_{tt}\|_{L^2}^2+\|(\nabla \bm{u},\nabla \bm{u}_t)\nabla^2 \bm{u}\|_{L^2}^2.
\end{align}
Combining \eqref{highorderu} and \eqref{highorderp}, we get \eqref{3.18'''}. {Hence, we complete the proof of Lemma \ref{le3.11}.}
\end{proof}

\subsection{Global well-posedness}

In this subsection we prove the following analytical results, including the global existence, uniqueness and exponential decay of solutions.
\begin{Theorem}\label{th1.2}
Let $\Omega$ be a bounded domain in $\mathbb{R}^d(d=2,3)$ with $\partial\Omega\in\mathcal{C}^3$. Assume that $(\bm{u}_{0}, \mathbb{F}_{0}, \theta_{0})\in H^2(\Omega)$ and satisfies the conditions
\begin{align*}
\diver\mathbb{F}_{0}^\top=0, \quad  \mathbb{F}_{0}^{lk}\nabla_l\mathbb{F}_{0}^{ij}=\mathbb{F}_{0}^{lj}\nabla_l\mathbb{F}_{0}^{ik}, \quad \det \mathbb{F}_{0}=1,
\end{align*}
and $\mathbb{E}_{0}^{ij}=\nabla_{j}\bm{X}_{0}^{i}$ for some $\bm{X}_{0}$ satisfying $\bm{X}_{0}-\bm{x}=\bm0$ on $\partial\Omega.$ Then there exists a positive number $\delta_{0}$ such that, if
\begin{align*}
\|( \bm{u}_{0}, \mathbb{F}_{0}-\mathbb{I}, \theta_{0}-1)\|_{H^2}\leq\delta_{0},
\end{align*}
the problem \eqref{1.1}--\eqref{1.2} has a unique solution $(\bm{u}, \mathbb{F}, \theta)\in\mathcal{C}([0,+\infty), H^2).$ Furthermore, the above solution decays exponentially to the equilibrium state $(\bm{0}, \mathbb{I}, 1)$, that is
\begin{align*}
\mathcal{H}(t)e^{Ct}+C\int_{0}^te^{Cs}(\|\nabla^3\bm{u}\|_{L^2}^2+\|\nabla^3\theta\|_{L^2}^2)ds\leq \mathcal{H}(0),
\end{align*}
where $\mathcal{H}(t)$ which is equivalent to
$\|(\bm{u},\mathbb{F}-\mathbb{I},\theta-1)\|_{H^2}^2+\|(\bm{u}_{t},\mathbb{F}_t,\theta_{t})\|_{L^2}^2.$
\end{Theorem}
\begin{Remark}
The quantities in \eqref{2.1'} were introduced by Sideris and Thomases \cite{Sideris-Thomases2004} for incompressible isotropic elastodynamics. For viscoelastic systems in a bounded domain, no boundary condition is prescribed for $\mathbb F$. Since $\mathbb K$ in \eqref{2.1'} is curl free, Lin et al. \cite{Lin-Zhang2008} introduced $\bm\varphi=\bm X-\bm x$, so that $\mathbb K^{ij}=\nabla_j\bm\varphi^i$. The condition $\bm u|_{\partial\Omega}=\bm0$ then gives $\bm\varphi|_{\partial\Omega}=\bm0$.
\end{Remark}

For completeness, we first give the local well-posedness of \eqref{1.1}--\eqref{1.2}, cf. \cite{Kagei-Kawashima2006}.
\begin{Proposition}\label{th1.1}
Assume that $(\bm{u}_{0}, \mathbb{F}_{0}, \theta_{0})\in H^2(\Omega),$ and $\Omega$ is a bounded domain in $\mathbb{R}^d(d=2,3)$ with $\partial\Omega\in\mathcal{C}^3.$ Then there exists a positive number $T$ such that the problem \eqref{1.1}--\eqref{1.2} has a unique solution $(\bm{u}, \mathbb{F}, \theta)\in \mathcal{C}([0,T], H^2(\Omega)).$ Furthermore, the solution satisfies $\mathbb{F}_{t}, \theta_{t}\in \mathcal{C}([0,T], H^1(\Omega)), \bm{u}\in L^2([0,T], H^3(\Omega))$, $\bm{u}_{t}\in \mathcal{C}([0,T], L^2(\Omega))\cap L^2([0,T], H^1(\Omega))$
and
\begin{align*}
\|(\bm{u}, \mathbb{F}, \theta)\|_{H^2}\lesssim \|(\bm{u}_{0}, \mathbb{F}_{0}, \theta_{0})\|_{H^2}.
\end{align*}
\end{Proposition}

Next, we derive the a priori estimates based on the lemmas in Subsection \ref{subsec3.2}. Once these estimates are established, we complete the proof of Theorem \ref{th1.2}.

Note that the energy estimates obtained in Section \ref{sec3} are all of form
\begin{align*}
\frac{d}{dt}\mathcal{E}(t)+\mathcal{D}(t)\lesssim \mathcal{B}(t)+\epsilon \mathcal{S}(t),\quad \epsilon\ll1,
\end{align*}
where $\mathcal{B}(t)$ contains some bad large terms. For clarity, we make a table to illustrate that the bad terms $\mathcal{B}(t)$ appeared in some row can be controlled by the dissipation $\mathcal{D}(t)$ located in other rows after multiplying them by a small constant.
\begin{table}[H]\centering\small
\caption{The bad terms $\mathcal B(t)$ and the estimates which control them.}\label{rest:table}
\renewcommand{\arraystretch}{1.22}
\begin{tabular}{ccc}
\toprule
Estimate&Bad terms $\mathcal B(t)$&Controlled by the left hand side of\\
\midrule
\eqref{3.1}, \eqref{3.9}&$\epsilon(\|\nabla^2\bm u\|_{L^2}^2+\|\nabla^2\bm\varphi\|_{H^1}^2)$&\eqref{3.18'}, \eqref{3.19'}\\
\eqref{3.21}, \eqref{3pressure}&$\|\nabla(\bm u_t,\bm\varphi)\|_{L^2}^2,\ \|\nabla(q,q_t)\|_{L^2}^2$&\eqref{3.1}, \eqref{3.9}\\
\eqref{3.18'}, \eqref{3.19'}&$\|\nabla\bm u_t\|_{L^2}^2$&\eqref{3.9}\\
\eqref{3.18''''}&$\epsilon\|(\nabla\bm u,\nabla\bm u_t)\|_{H^1}^2$&\eqref{3.18''}, \eqref{3.18'''}\\
\eqref{3.18''}&$\|\nabla^2\bm u\|_{L^2}^2$&\eqref{3.18'}\\
\eqref{3.18'''}&$\|\bm u_{tt}\|_{L^2}^2,\ \|(\nabla\bm u,\nabla\bm u_t)\|_{L^2}^2$&\eqref{3.18''}, \eqref{3.9}\\
\bottomrule
\end{tabular}
\end{table}

Now, let us do the derivations in detail. Let $\tilde{\epsilon}>0$ be any small constant, which can be different from line to line. Applying $\eqref{3.17}\times\tilde{\epsilon}+\eqref{3.1}+\eqref{3.9}$, we have
\begin{align}\label{zong1}
\frac{d}{dt}\|(\bm{u}, q, \nabla\bm{\varphi}, \bm{u}_{t}, q_{t}, \nabla\bm{\varphi}_{t})\|_{L^2}^2+\|(\nabla \bm{u},\nabla q, \nabla\bm{\varphi}, \na \bm{u}_t, \nabla q_t)\|_{L^2}^2\le \epsilon(\|\nabla^2 \bm{u}\|_{L^{2}}^2+\|\nabla^2 \bm{\varphi}\|_{H^{1}}^2).
\end{align}
Adding $[\eqref{3.21}+\eqref{3pressure}+\eqref{3.18'}+\eqref{3.19'}]\times \tilde{\epsilon}$ to \eqref{zong1}, we have
\begin{align}\label{zong2}
&\frac{d}{dt}\|(\bm{u},q, \nabla \bm{u},\nabla q, \nabla\bm{\varphi}, \nabla^2\bm{\varphi},\nabla^3\bm{\varphi}, \bm{u}_{t}, q_{t}, \nabla\bm{\varphi}_{t})\|_{L^2}^2\nonumber\\
&\quad+\|(\nabla \bm{u},\nabla^2 \bm{u},\nabla^3 \bm{u},\nabla q, \nabla^2 q,\nabla^3 q,  \nabla\bm{\varphi},\nabla^2\bm{\varphi},\nabla^3\bm{\varphi},\bm{u}_t,\na \bm{u}_t, \nabla q_t)\|_{L^2}^2\le0.
\end{align}
Applying $\eqref{3.18'''}\times\tilde{\epsilon}^2+\eqref{3.18''}\times\tilde{\epsilon}+\eqref{3.18''''}+\eqref{zong2}$, by choosing $\tilde{\epsilon}>0$ to be small enough so that the right-hand side term $\|\bm{u}_{tt}\|_{L^2}^2$ in $\eqref{3.18'''}$ can be absorbed by the left-hand side of $\eqref{3.18''}$ and the right-hand side term $\|\nabla^2\bm{u}\|_{L^2}^2$ in $\eqref{3.18''}$ can be absorbed by the left-hand side of $\eqref{zong2}$, respectively, we have
\begin{align}\label{zong3}
&\frac{d}{dt}\|(\bm{u},q, \nabla \bm{u},\nabla q, \Delta \bm{u},\Delta q, \nabla\bm{\varphi}, \nabla^2\bm{\varphi},\nabla^3\bm{\varphi}, \bm{u}_{t}, q_{t}, \nabla \bm{u}_{t}, \nabla q_{t}, \nabla\bm{\varphi}_{t})\|_{L^2}^2\nonumber\\
&\quad+\|(\nabla \bm{u},\nabla^2 \bm{u},\nabla^3 \bm{u},\nabla q, \nabla^2 q,\nabla^3 q,  \nabla\bm{\varphi},\nabla^2\bm{\varphi},\nabla^3\bm{\varphi},\bm{u}_t,\na \bm{u}_t,\bm{u}_{tt},\Delta \bm{u}_t, \nabla q_t,\Delta q_t)\|_{L^2}^2\le0.
\end{align}
We collect all the terms under the time derivative in \eqref{zong3} and then denote all of them by $Y(t)$. Then \eqref{zong3} becomes
\begin{align}\label{zong9}
&\frac{d}{dt}Y(t)+C\Big(Y(t)+\|(\bm{u}_{tt},\nabla^2 \bm{u}_t,\nabla^2 q_t)\|_{L^2}^2+\|\nabla^3(\bm{u},q)\|_{L^2}^2\Big)\le0.
\end{align}
Collecting the terms in \eqref{zong3} yields
\begin{align}\label{4.6}
Y(t)\sim\|(\bm{u},q)\|_{H^2}^2+\|\bm{\varphi}\|_{H^3}^2+\|(\bm{u}_{t},q_{t})\|_{H^1}^2+\|\nabla\bm{\varphi}_{t}\|_{L^2}^2.
\end{align}
Applying Gronwall's inequality to \eqref{zong9}, we obtain
\begin{align}\label{4.6'}
&Y(t)e^{Ct}+C\int_{0}^{t}e^{Cs}\Big(\|(\bm{u}_{tt},\nabla^2 \bm{u}_t,\nabla^2 q_t)\|_{L^2}^2+\|\nabla^3(\bm{u},q)\|_{L^2}^2\Big)\,\,ds\le Y(0).
\end{align}
\begingroup\par
Next, we give the relation between $Y(t)$ and the original unknowns.
\begin{Lemma}\label{rest:equiv}
Suppose that the smallness assumption in Section 4 holds. Then $Y(t)$ is equivalent to
\begin{align}\label{rest:E}
\mathcal E(t):=\|(\bm u,\mathbb F-\mathbb I,\theta-1)\|_{H^2}^2
+\|(\bm u_t,\mathbb F_t,\theta_t)\|_{L^2}^2,
\end{align}
that is, $C^{-1}\mathcal E(t)\leq Y(t)\leq C\mathcal E(t)$ for a constant $C>0$ independent of $t$ and $\epsilon$.
\end{Lemma}
\begin{proof}
By \eqref{special} and the smallness of $\nabla\bm\varphi$ in $H^2$, $\|\mathbb F-\mathbb I\|_{H^2}$ and $\|\nabla\bm\varphi\|_{H^2}$ are equivalent. Note that $\|q\|_{H^2}=\|\theta-1\|_{H^2}$, and $\|\bm\varphi\|_{H^3}$ is equivalent to $\|\nabla\bm\varphi\|_{H^2}$ by Poincar\'e's inequality since $\bm\varphi|_{\partial\Omega}=\bm0$. From $\eqref{2.5}_2$, we have
\begin{align*}
\|\nabla\bm\varphi_t\|_{L^2}\lesssim\|\nabla\bm u\|_{L^2}+\|\nabla(\bm u\cdot\nabla\bm\varphi)\|_{L^2}
\lesssim\|\nabla\bm u\|_{L^2}+\epsilon\|\nabla\bm\varphi\|_{H^2}.
\end{align*}
Taking $\partial_t$ on both sides of $\mathbb F=(\mathbb I+\mathbb K)^{-1}$ with $\mathbb K^{ij}=\nabla_j\bm\varphi^i$, we have $\mathbb F_t=-\nabla\bm\varphi_t+O(|\nabla\bm\varphi|)\nabla\bm\varphi_t$, and hence $\|\mathbb F_t\|_{L^2}\sim\|\nabla\bm\varphi_t\|_{L^2}$ for $\epsilon$ small. Note that $\theta_t=q_t$ and $\|\bm u_t\|_{L^2}$ is contained in $Y$. Together with \eqref{4.6}, we complete the proof of Lemma \ref{rest:equiv}.
\end{proof}
\par\endgroup

Combining \eqref{4.6}--\eqref{4.6'} {with Lemma \ref{rest:equiv}}, there exists a functional $\mathcal{H}(t)$ satisfying
\begin{align*}
\mathcal{H}(t)\sim \|(\bm{u},\mathbb{F}-\mathbb{I},\theta-1)\|_{H^2}^2
+\|(\bm{u}_{t},\mathbb{F}_t
,\theta_{t})\|_{L^2}^2
\end{align*}
such that
\begin{align*}
\mathcal{H}(t)e^{Ct}+C\int_{0}^te^{Cs}\|\nabla^3(\bm{u},\theta)\|_{L^2}^2\,ds\lesssim \mathcal{H}(0)\lesssim \|( \bm{u}_{0}, \mathbb{F}_{0}-\mathbb{I},\theta_{0}-1)\|_{H^2}^2.
\end{align*}
\begingroup\par
Therefore, we obtain the exponential decay of $\mathcal H(t)$, and hence of $\|(\bm u,\mathbb F-\mathbb I,\theta-1)\|_{H^2}$. Choosing $\delta_0$ small enough such that $\mathcal H(0)$ satisfies the smallness assumption in Section 4, the a priori estimate holds for the local solution in Proposition \ref{th1.1} on $[0,T]$. Since $\mathcal H(t)\lesssim\mathcal H(0)e^{-Ct}$ is bounded by the initial data, the solution can be extended to all $t>0$ by the continuity argument, and the uniqueness is given in Proposition \ref{th1.1}. Hence, we complete the proof of Theorem \ref{th1.2}.
\begin{Remark}
As for the case $d=2$, we replace
\begin{align*}
\|fg\|_{L^2}&\lesssim\|f\|_{L^3}\|g\|_{L^6}
\lesssim\|f\|_{L^2}^{1/2}\|\nabla f\|_{L^2}^{1/2}\|\nabla g\|_{L^2}\\
\text{with}\quad
\|fg\|_{L^2}&\lesssim\|f\|_{L^4}\|g\|_{L^4}
\lesssim\|f\|_{L^2}^{1/2}\|\nabla f\|_{L^2}^{1/2}\|g\|_{L^2}^{1/2}\|\nabla g\|_{L^2}^{1/2}
\end{align*}
in the estimates of Section 4, and the other estimates are unchanged. Therefore, Theorem \ref{th1.2} also holds for $d=2$.
\end{Remark}

\par\endgroup

\newcommand{\dt}{\Delta t}
\newcommand{\nn}[1]{\|#1\|_h}
\newcommand{\ee}[2]{#1\!\times\!10^{#2}}
\newcommand{\ip}[2]{(#1,#2)_h}
\newcommand{\grad}{\mathcal G_h}
\newcommand{\symg}{\mathcal D_h}

\newcommand{\Id}{\mathrm{Id}}
\newcommand{\dep}{\widehat{\mathbb{G}}}
\begingroup

\section{Finite volume approximation}\label{sec:fv}
In this section we consider the initial-boundary value problem \eqref{1.1}--\eqref{1.2} with
$\bm{u}=\bm0$ and $\theta=1$ on $\partial\Omega$. We take $c=1$ as in Section 1. Put $\mathbb{G}=\mathbb{F}-\mathbb{I}$. We use $(\nabla \bm{u})_{ij}=\partial_j \bm{u}_i$ and $(\diver A)_i=\sum_j\partial_j A_{ij}$. The discretization is given on a uniform Cartesian mesh. In order to cancel the elastic terms in the energy estimate, we shall take one factor of the elastic stress at the new time level.

\subsection{The energy of the perturbation}
By Lemma~\ref{le5.1}, $\diver \mathbb{F}^\top=0$. It follows that
\begin{equation}\label{eq:shift}
 \diver(\mathbb{F} \mathbb{F}^\top)=\diver(\mathbb{G} \mathbb{F}^\top),\qquad
 \mathbb{G}_t+\bm{u}\cdot\nabla \mathbb{G}=(\nabla \bm{u})\mathbb{F} .
\end{equation}
Multiplying the momentum equation by $\bm{u}$ and the second equation in \eqref{eq:shift} by $\mathbb{G}$, we see that the two terms involving $\mathbb{G} \mathbb{F}^\top:\nabla \bm{u}$ cancel. Since $\diver \bm{u}=0$, we have $\mu\Delta \bm{u}=\diver(2\mu \mathcal{D}(\bm{u}))$. Hence, integrating by parts and using the boundary condition, we have
\begin{equation}
 \frac{d}{dt}\int_\Omega\frac{|\bm{u}|^2+|\mathbb{G}|^2}{2}\,d\bm x
 +\int_\Omega 2\mu |\mathcal{D}(\bm{u})|^2\,d\bm x=0 .
\end{equation}
Let $\Psi(s)=s-1-\log s$ for $s>0$. For a smooth solution with positive temperature, we multiply the temperature equation by $\Psi'(\theta)=1-1/\theta$. The boundary integral due to heat conduction vanishes since $\Psi'(1)=0$. Adding the resulting identity to the above equation gives
\begin{equation}\label{eq:relative}
 \frac{d}{dt}\int_\Omega\left(\frac{|\bm{u}|^2+|\mathbb{G}|^2}{2}+\Psi(\theta)\right)d\bm x
 +\int_\Omega\left(\frac{2\mu|\mathcal{D}(\bm{u})|^2}{\theta}+
             \kappa\frac{|\nabla\theta|^2}{\theta^2}\right)d\bm x=0 .
\end{equation}
In particular, the density of the viscous heating in \eqref{eq:relative} is determined by the symmetric gradient. Although $\int_\Omega |\nabla \bm{u}|^2d\bm x=2\int_\Omega |\mathcal{D}(\bm{u})|^2d\bm x$, the corresponding densities need not coincide at a given point. We shall use the same discrete symmetric gradient in the momentum and temperature equations.

\subsection{Discretization of the fluxes}
Let $\mathcal T_h$ be a partition of $(0,1)^d$, $d=2,3$, into control volumes $P$ of side length $h$. Denote by $V=h^d$ the cell volume and by $S_f=h^{d-1}$ the area of a face. All the unknowns are located at the cell centres. We write
\[
 \ip{v}{w}=V\sum_{P\in\mathcal T_h}v_P:w_P,\qquad
 \nn{v}^2=\ip{v}{v},
\]
where the product is understood componentwise and summed over the components. The superscript $*$ denotes the adjoint in this inner product. Since the cells have the same volume, the adjoint matrix is the transpose.

For a quantity $v$ having homogeneous Dirichlet boundary values, set
\begin{equation}\label{eq:operators}
 (D_jv)_P=\frac{v_{P+e_j}-v_{P-e_j}}{2h},\qquad
 (Hv)_P=\frac1V\sum_{f\subset\partial P}\tau_f(v_P-v_N),
 \qquad \tau_f=\frac{S_f}{d_f}.
\end{equation}
In the first formula the ghost value across a wall is $-v_P$. In the second formula $N$ denotes the neighbouring cell and $d_f=h$ for an interior face. On a wall we set $v_N=0$ and $d_f=h/2$. Thus $H$ is the two-point approximation of the negative Laplacian. We apply $H$ to $\theta-1$ in the temperature equation. Put
\[
 (\grad v)_{ij}=D_jv_i,\qquad
 \symg v=\tfrac12(\grad v+(\grad v)^\top),\qquad Bv=\tr(\grad v).
\]

For an interior face $f=P|N$ with normal $\bm e_j$ pointing from $P$ to $N$, we use the following flux and pressure stabilization, where $\bm S_f=S_f\,\bm e_j$ is the outward area vector of $P$:
\begin{equation}\label{eq:flux}
 \phi_{Pf}=\frac{\bm{u}_P+\bm{u}_N}{2}\cdot\bm S_f+\beta h S_f(p_P-p_N),
 \qquad (\mathcal{P}p)_P=\beta\sum_{N\sim P}(p_P-p_N),
\end{equation}
where $\beta>0$ and $N\sim P$ ranges over the interior neighbours of $P$. We set $\phi_{Nf}=-\phi_{Pf}$ and $\phi_{Pf}=0$ on a wall. Hence
\begin{equation}\label{eq:balance}
 \frac1V\sum_{f\subset\partial P}\phi_{Pf}=(B \bm{u}+\mathcal{P}p)_P,\qquad
 \ip{\mathcal{P}p}{p}=\beta V\sum_{P|N}(p_P-p_N)^2.
\end{equation}
Each interior face occurs once in the last sum. The pressure term in the momentum equation is $-B^*p$. When $B \bm{u}+\mathcal{P}p=0$, its contribution to the energy is $\ip{\mathcal{P}p}{p}$. In particular, the corrected flux is divergence free in each cell, whereas $B \bm{u}$ need not vanish.

For an outward flux $\phi_{Pf}$ let $\phi_{Pf}^{+}=\max(\phi_{Pf},0)$ and $\phi_{Pf}^{-}=\min(\phi_{Pf},0)$. The first order upwind approximation reads
\begin{equation}\label{eq:conv}
 (C(\phi)z)_P=\frac1V\sum_{f=P|N\subset\partial P}
   \left(\phi_{Pf}^{+}z_P+\phi_{Pf}^{-}z_N\right).
\end{equation}
No value of $\mathbb{F}$ at the wall is needed. In fact, the flux there is zero. If the left hand side of \eqref{eq:balance} vanishes in every cell, then $C(\phi)1=0$ and
\begin{equation}\label{eq:up}
 \ip{C(\phi)z}{z}=\frac12\sum_{P|N}|\phi_{Pf}|\,|z_P-z_N|^2=:W_\phi(z).
\end{equation}
To see this, for a face directed by the flow from $P$ to $N$ one writes $2z_P:(z_P-z_N)=|z_P|^2-|z_N|^2+|z_P-z_N|^2$ and sums over the faces. The first two terms cancel by the flux balance.

\subsection{The viscous term and the heat source}
The symmetric gradient evaluated at the cell centres uses centred differences. We supplement the corresponding quadratic form with the difference between the two-point and the centred gradient forms. For a scalar grid function define
\[
 S_0=H-\sum_{j=1}^d D_j^*D_j .
\]
Let $S$ act on each velocity component as $\mu S_0$. The discrete viscous operator and the heat source are given by
\begin{equation}\label{eq:viscosity}
 A=2\mu\symg^*\symg+S,\qquad Q_P(v)=2\mu|(\symg v)_P|^2 .
\end{equation}
\begin{Lemma}\label{lem:viscosity}
For the mesh and boundary values in \eqref{eq:operators}, one has
\begin{equation}\label{eq:work}
 \ip{Av}{v}=V\sum_P Q_P(v)+\ip{Sv}{v},\qquad \ip{Sv}{v}\ge0.
\end{equation}
\end{Lemma}
\begin{proof}
For a scalar component $w$, let $s_{P,j}^+=(w_{P+e_j}-w_P)/h$ and $s_{P,j}^-=(w_P-w_{P-e_j})/h$ with the odd extension at a wall. The two-point form is
\[
 \ip{Hw}{w}=\frac V2\sum_{P,j}\big((s_{P,j}^+)^2+(s_{P,j}^-)^2\big).
\]
An interior difference enters twice. At a wall the contribution is $2Vw_P^2/h^2$, as prescribed by \eqref{eq:operators}. Since $D_j w=(s_{P,j}^++s_{P,j}^-)/2$ in $P$, we obtain
\begin{equation}\label{eq:variance}
 \ip{S_0w}{w}=\frac V4\sum_{P,j}(s_{P,j}^+-s_{P,j}^-)^2.
\end{equation}
Summing over the velocity components and using the adjoint in \eqref{eq:viscosity} proves \eqref{eq:work}.
\end{proof}
Only the first term on the right hand side of \eqref{eq:work} enters the temperature equation. The second term contributes to the numerical dissipation. For smooth samples with zero boundary trace, the difference of the two slopes in \eqref{eq:variance} is $O(h)$, including the cells next to the wall. Consequently the stabilization is $O(h^2)$ in this quadratic form.

\subsection{Time discretization}
Let $t_n=n\dt$, $C^n=C(\phi^n)$, $M_n=\Id/\dt+C^n$ and $\mathbb{G}^n=\mathbb{F}^n-\mathbb{I}$. The velocity and the initial deformation and temperature are sampled at the cell centres. To determine the initial convective flux we solve $\mathcal{P}p^0=-B \bm{u}^0$ and apply \eqref{eq:flux}. This system is compatible since the sum of the entries of $B \bm{u}^0$ is zero. The initial pressure so obtained is used only to balance the flux.

For given $\mathbb{F}^n$, introduce the linear mapping
\begin{equation}\label{eq:stretch}
 L_n v=(\grad v)\mathbb{F}^n,\qquad
 \ip{L_n^*Z}{v}=\ip{Z}{(\grad v)\mathbb{F}^n}
                =\ip{Z(\mathbb{F}^n)^\top}{\grad v}.
\end{equation}
Thus the same gradient enters the elastic force and the deformation equation. Integrating the transport equation over a control volume $P$, we first solve for the auxiliary deformation without the stretching term and obtain
\[
 V\frac{\dep_P^{n+1}-\mathbb{G}_P^n}{\dt}
 +\sum_{f=P|N\subset\partial P}\big((\phi_{Pf}^{n})^+\dep_P^{n+1}
 +(\phi_{Pf}^{n})^-\dep_N^{n+1}\big)=0,
\]
where only interior faces enter the sum. The stretching term is then evaluated with the new velocity and the old value of $\mathbb{F}$.

The fully discrete approximation is given by
\begin{subequations}\label{eq:method}
\begin{align}
 M_n\dep^{n+1}&=\mathbb{G}^n/\dt, \label{eq:hat}\\
 (M_n+A)\bm{u}^{n+1}-B^*p^{n+1}+L_n^*\mathbb{G}^{n+1}&=\bm{u}^n/\dt,\label{eq:mom}\\
 B \bm{u}^{n+1}+\mathcal{P}p^{n+1}&=0,\label{eq:cont}\\
 \mathbb{G}^{n+1}-\dep^{n+1}&=\dt L_n \bm{u}^{n+1},\label{eq:rec}\\
 \frac{\theta^{n+1}-\theta^n}{\dt}+C^{n+1}\theta^{n+1}
 +\kappa H(\theta^{n+1}-1)&=Q(\bm{u}^{n+1}).\label{eq:heat}
\end{align}
\end{subequations}
Here $M_n$ acts on each component. For example, integrating the temperature equation over $P$ and using the upwind value $\theta_f^{n+1,\mathrm{up}}$, we have
\begin{equation}\label{eq:cell}
 \frac{V}{\dt}(\theta_P^{n+1}-\theta_P^n)
 +\sum_{f\subset\partial P}\phi_{Pf}^{n+1}\theta_f^{n+1,\mathrm{up}}
 +\kappa\sum_{f\subset\partial P}\tau_f(\theta_P^{n+1}-\theta_N^{n+1})
 =V Q_P(\bm{u}^{n+1}),
\end{equation}
where $\theta_N^{n+1}=1$ on the wall. More precisely, let $\bm n_f$ be the unit outward normal of the control volume $P$ on the face $f$, which equals $\pm\bm e_j$ on an interior face and the unit outward normal to $\partial\Omega$ on a boundary face. Then the two-point approximation to the heat flux across $f$ is obtained from
\[
 -\kappa\int_f\nabla\theta^{n+1}\cdot\bm n_f\,dS
 \simeq -\kappa S_f\frac{\theta_N^{n+1}-\theta_P^{n+1}}{d_f}.
\]
At a boundary face the distance from $P$ to the wall is $h/2$. The interior heat fluxes cancel in the sum over $P$. Hence
\begin{equation}\label{eq:wall}
 V\sum_P(\theta_P^{n+1}-\theta_P^n)
 +\dt\kappa\sum_{f\subset\partial\Omega}\tau_f(\theta_P^{n+1}-1)
 =\dt V\sum_P Q_P(\bm{u}^{n+1}).
\end{equation}
The wall contribution in \eqref{eq:wall} is retained in the numerical heat balance.

\subsection{Solution procedure}
Equations \eqref{eq:mom} and \eqref{eq:rec} involve both $\bm{u}^{n+1}$ and $\mathbb{G}^{n+1}$. Substitution of \eqref{eq:rec} into \eqref{eq:mom} gives the following linear system:
\begin{equation}\label{eq:block}
 \begin{pmatrix}
 M_n+A+\dt L_n^*L_n&-B^*\\
 B&\mathcal{P}
 \end{pmatrix}
 \binom{\bm{u}^{n+1}}{p^{n+1}}=
 \binom{\bm{u}^n/\dt-L_n^*\dep^{n+1}}{0}.
\end{equation}
In particular, the additional term satisfies
$\ip{L_n^*L_n v}{v}=\nn{(\grad v)\mathbb{F}^n}^2$.
The solution steps of the procedure are as follows.
\begin{enumerate}
\setlength{\itemsep}{1pt}\setlength{\topsep}{2pt}
\item Solve \eqref{eq:hat} for $\dep^{n+1}$ using the old flux.
\item Solve \eqref{eq:block} for $(\bm{u}^{n+1},p^{n+1})$ and calculate $\phi^{n+1}$ by \eqref{eq:flux}.
\item Recover $\mathbb{G}^{n+1}$ by \eqref{eq:rec} and set $\mathbb{F}^{n+1}=\mathbb{I}+\mathbb{G}^{n+1}$.
\item Compute $Q(\bm{u}^{n+1})$ and solve \eqref{eq:heat} for $\theta^{n+1}$.
\end{enumerate}
No iteration between the velocity and deformation equations is needed. We fix the pressure by setting its value in the first cell to zero. In the implementation we add one to the first diagonal entry of $\mathcal{P}$ in the pressure solve. Summing the constraint equations gives $p_1=0$, since the column sums of $\mathcal{P}$ and $B$ vanish. The original cell balances therefore hold.

\subsection{Solvability and positivity}
\begin{Proposition}\label{prop:positive}
Let $\mu,\kappa,\beta$ and $\dt$ be positive and let the initial temperature be positive in every cell. Problem \eqref{eq:method} has a unique solution at each time level after fixing the pressure constant. Moreover,
\begin{equation}\label{eq:minimum}
 \min_P\theta_P^{n+1}\ge\min\{1,\min_P\theta_P^n\}>0.
\end{equation}
\end{Proposition}
\begin{proof}
By \eqref{eq:up}, $\ip{M_nz}{z}\ge\nn{z}^2/\dt$, which gives the unique solvability of \eqref{eq:hat}. For a solution $(v,\pi)$ of the homogeneous system in \eqref{eq:block}, take the inner product of the first equation with $v$ and use $Bv=-\mathcal{P}\pi$. We obtain
\[
 \frac1{\dt}\nn{v}^2+W_{\phi^n}(v)+\ip{Av}{v}
 +\dt\nn{L_n v}^2+\ip{\mathcal{P}\pi}{\pi}=0 .
\]
Lemma \ref{lem:viscosity} and \eqref{eq:balance} give $v=0$, and $\pi$ is constant on the connected mesh. This proves the assertion for the velocity and pressure. Equation \eqref{eq:rec} then determines the deformation uniquely.

Let $A_\theta$ be the matrix in \eqref{eq:cell} and $b_\theta$ its right hand side after the prescribed wall values have been moved to the right. For an interior neighbour $N$,
\[
 (A_\theta)_{PN}=(\phi_{Pf}^{n+1})^--\kappa\tau_f\le0 .
\]
By the flux balance,
\[
 (A_\theta)_{PP}-\sum_{N\ne P}|(A_\theta)_{PN}|
 =V/\dt+\kappa\sum_{f\subset\partial P\cap\partial\Omega}\tau_f>0.
\]
The matrix is a nonsingular $M$-matrix. Indeed, if $A_\theta z\ge0$ and the minimum of $z$ were negative, the row at this minimum would give a negative entry in $A_\theta z$. For $m=\min\{1,\min_P\theta_P^n\}$ we have
\[
 (b_\theta-A_\theta m\mathbf1)_P
 =\frac V{\dt}(\theta_P^n-m)+VQ_P(\bm{u}^{n+1})
 +\kappa\sum_{f\subset\partial P\cap\partial\Omega}\tau_f(1-m)\ge0 .
\]
This yields \eqref{eq:minimum}. The initial flux is balanced by construction and \eqref{eq:cont} gives the same property at the next step. The proof follows by induction.
\end{proof}
For $(\bm{u}^n,\mathbb{F}^n,\theta^n)=(\bm0,\mathbb{I},1)$, substitution in the above equations gives $\dep^{n+1}=\mathbb O$, $\bm{u}^{n+1}=\bm0$, $\mathbb{G}^{n+1}=\mathbb O$ and $\theta^{n+1}=1$. Thus the constant equilibrium is preserved.

\subsection{Discrete free energy}
Denote the mechanical energy and the relative free energy by
\begin{equation}\label{eq:energy}
 E_m^n=\tfrac12(\nn{\bm{u}^n}^2+\nn{\mathbb{G}^n}^2),\qquad
 E_h^n=E_m^n+V\sum_P\Psi(\theta_P^n).
\end{equation}
The terms due to time discretization, upwinding and stabilization can be evaluated separately.

To simplify the notation in the following proof, we write $z^+=z^{n+1}$, $\dep=\dep^{n+1}$ and $Q_P^+=Q_P(\bm{u}^+)$. For the upwind sum below, $P\to N$ denotes a face directed from the upstream cell to the downstream cell at the new time level. Put
\begin{align*}
 N_m={}&\tfrac12\big(\nn{\bm{u}^+-\bm{u}^n}^2+\nn{\dep-\mathbb{G}^n}^2+\nn{\mathbb{G}^+-\dep}^2\big)\\
 &+\dt\big(W_{\phi^n}(\bm{u}^+)+W_{\phi^n}(\dep)+\ip{S\bm{u}^+}{\bm{u}^+}+\ip{\mathcal{P}p^+}{p^+}\big),\\
 N_\theta={}& V\sum_P\Psi(\theta_P^n/\theta_P^+)
       +\dt\sum_{P\to N}|\phi_{Pf}^{n+1}|\Psi(\theta_P^+/\theta_N^+).
\end{align*}

\begin{Theorem}\label{th:energy}
Under the assumptions of Proposition \ref{prop:positive}, the finite volume scheme \eqref{eq:method} satisfies
\begin{equation}\label{eq:free}
 E_h^{n+1}-E_h^n+N_m+N_\theta
 +\dt V\sum_P\frac{Q_P^+}{\theta_P^+}
 +\kappa\dt\sum_f\tau_f
       \frac{(\theta_P^+-\theta_N^+)^2}{\theta_P^+\theta_N^+}=0 .
\end{equation}
The last sum includes the boundary faces with $\theta_N^+=1$. In particular,
$0\le E_h^{n+1}\le E_h^n$ for any $\dt>0$.
\end{Theorem}
\begin{proof}
Take the discrete inner products of \eqref{eq:hat}, \eqref{eq:mom} and \eqref{eq:rec} with $\dt\dep$, $\dt \bm{u}^+$ and $\mathbb{G}^+$, respectively. From \eqref{eq:stretch} we have $\ip{L_n^*\mathbb{G}^+}{\bm{u}^+}=\ip{\mathbb{G}^+}{L_n \bm{u}^+}$. In fact, the work of the semi-implicit stress is
\[
 \dt V\sum_P \big(\mathbb{G}_P^+(\mathbb{F}_P^n)^\top\big):(\grad \bm{u}^+)_P
 = V\sum_P \mathbb{G}_P^+:(\mathbb{G}_P^+-\dep_P).
\]
Thus the elastic terms cancel. Using $2(a-b):a=|a|^2-|b|^2+|a-b|^2$, \eqref{eq:up} and \eqref{eq:work}, we obtain
\begin{equation}\label{eq:mechanical}
 E_m^{n+1}-E_m^n+N_m+\dt V\sum_P Q_P^+=0.
\end{equation}
Next, multiply \eqref{eq:cell} by $\dt\Psi'(\theta_P^+)$ and sum over $P$. For $a,b>0$ we use
\[
 (a-b)\Psi'(a)=\Psi(a)-\Psi(b)+\Psi(b/a).
\]
The time difference gives the increment in the thermal part of \eqref{eq:energy} and the first term of $N_\theta$. By \eqref{eq:cont}, the convective term in each cell can be written as a sum of incoming flux magnitudes times the difference between the cell value and the upstream value. More precisely, the contribution of a face $P\to N$ to this sum after multiplication is
\[
 \dt |\phi_{Pf}^{n+1}|(\theta_N^+-\theta_P^+)\Psi'(\theta_N^+)
 =\dt |\phi_{Pf}^{n+1}|\big(\Psi(\theta_N^+)-\Psi(\theta_P^+)
 +\Psi(\theta_P^+/\theta_N^+)\big).
\]
The differences of $\Psi$ sum to zero by the flux balance. The remaining sum gives the second term of $N_\theta$. Finally,
\[
 (a-b)(\Psi'(a)-\Psi'(b))=(a-b)^2/(ab).
\]
This formula applies to the wall as well, since $\Psi'(1)=0$. The right hand side is $\dt V\sum_P Q_P^+(1-1/\theta_P^+)$. Addition to \eqref{eq:mechanical} yields \eqref{eq:free}. All the dissipation terms are nonnegative by convexity of $\Psi$, \eqref{eq:up}, \eqref{eq:balance} and Lemma \ref{lem:viscosity}.
\end{proof}

\subsection{Consistency and scope of the estimate}
For a smooth solution, adding the transport and recovery equations replaces the convected $\mathbb{G}^{n+1}$ by $\dep^{n+1}=\mathbb{G}^{n+1}-\dt L_n \bm{u}^{n+1}$. For smooth space-time samples this splitting and the lagged coefficients give a first order temporal approximation. In the interior the upwind flux is formally first order in space. The centred differences are second order there and the pressure correction to the normal velocity is $O(h^2)$ for a smooth pressure. The estimate following \eqref{eq:variance} concerns the quadratic form. It does not give a uniform pointwise truncation estimate at the wall.

The derivation of \eqref{eq:shift} uses the continuous compatibility condition. The recovery step determines $\mathbb F^{n+1}$ by transport and stretching, without separately enforcing $\diver (\mathbb F^{n+1})^\top=0$ or $\det \mathbb F^{n+1}=1$. The resulting identity \eqref{eq:free} controls the relative free energy; the higher order functional in Theorem~\ref{th1.2} also involves spatial derivatives of the deformation and time derivatives.
\section{Numerical experiments}\label{se5}
In this section, we first examine the temporal and spatial accuracy of the scheme \eqref{eq:method}. Then we study the evolution of the velocity, the deformation gradient and the temperature near $(\bm{0},\mathbb{I},1)$. We take $\Omega=(0,1)^d$, $d=2,3$, $c=1$, $\mu=0.05$ and $\kappa=0.04$. On $\partial\Omega$ we prescribe $\bm{u}=\bm{0}$ and $\theta=1$. No boundary value of $\mathbb{F}$ is prescribed. Unless otherwise stated, $\beta=0.1$ in \eqref{eq:flux}.

\subsection{Initial data and solution of the linear systems}
Let $s_i=\sin(\pi x_i)$. We choose
\begin{align*}
 \bm{u}_0&=a\big(s_1^2\sin(2\pi x_2),-s_2^2\sin(2\pi x_1),0\big)
 \prod_{j=3}^d s_j^2,\qquad
 \theta_0=1+b\prod_{j=1}^d s_j .
\end{align*}
For $d=2$ the third component is omitted and the empty product is one. A direct calculation gives $\diver\bm{u}_0=0$ and $\bm{u}_0|_{\partial\Omega}=\bm{0}$.

In order to perturb the deformation gradient, we put $\bm y=(x_1-1/2,x_2-1/2)$ and
\[
 \alpha=\eta(1-|\bm y|^2/0.48^2)_+^5\prod_{j=3}^d s_j^2 .
\]
Let $\bm{X}_0$ rotate $\bm y$ about the centre through the angle $\alpha$, leaving $x_3$ unchanged in three dimensions. Denote the rotation matrix by $R_\alpha$ and set $\bm v=(-\bm y_2,\bm y_1,0)^\top$, with the same convention for $d=2$. Then $\bm X_0=\bm x$ on $\partial\Omega$ and
\[
 \nabla\bm X_0=R_\alpha(\mathbb I+\bm v\otimes\nabla\alpha),\qquad
 \mathbb F_0=(\mathbb I-\bm v\otimes\nabla\alpha)R_\alpha^\top.
\]
Since $\bm v\cdot\nabla\alpha=0$, we have $\mathbb F_0=(\nabla\bm X_0)^{-1}$ and $\det\mathbb F_0=1$. The Piola identity yields $\diver\mathbb F_0^\top=0$. The columns of $\mathbb F_0$ commute since they are the coordinate vector fields of the inverse map. In particular, $\eta=0$ gives $\mathbb F_0=\mathbb I$.

For $(a,b,\eta)=(0.05,0,0)$ on $8^3$ cells, we used $\dt=0.025$ and $T=1$ with both solvers. The largest absolute differences over all cells and components at $T=1$ were $2.80\times 10^{-15}$ for $\bm u$, $1.57\times 10^{-15}$ for $\mathbb F$ and $2.22\times 10^{-15}$ for $\theta$. The largest difference in $E_h$ over the 40 time steps was $2.73\times 10^{-18}$ or less. In a separate run with the same data we recorded the pressure and the normal velocity on each interior face at every step. With the same pressure normalization the maximum absolute differences over all steps were $7.23\times 10^{-13}$ or less for the pressure and $1.65\times 10^{-14}$ or less for the corrected normal velocity. We used the iterative solver for the $20^3$ and $32^3$ grids.

\subsection{Convergence tests}
For $a=\eta=0$ and $b=-0.1$ the exact solution is
\[
 \bm u=\bm 0,\qquad \mathbb F=\mathbb I,\qquad
 \theta=1+b\exp(-d\pi^2\kappa t)\prod_{j=1}^d s_j.
\]
On the square, with $\dt=10^{-4}$ and $T=0.001$, the discrete $L^2$ errors of the temperature are $5.06\times 10^{-7}$, $1.28\times 10^{-7}$, $3.32\times 10^{-8}$, $9.48\times 10^{-9}$ and $3.54\times 10^{-9}$ for $1/h=8,16,32,64$ and $128$, respectively. On the cube, with $\dt=0.001$ and $T=0.005$, the errors are $1.06\times 10^{-5}$, $4.83\times 10^{-6}$ and $2.78\times 10^{-6}$ for $1/h=4,6,8$. These errors include the effect of the time discretization.

Next we take $(a,b,\eta)=(0.05,-0.1,0)$. For $z=\bm u,\mathbb F,\theta$ we compute at the same final time
\[
 e_{\dt}(z)=\nn{z_{\dt}-z_{\dt/2}},\qquad
 e_h(z)=\nn{z_h-\mathcal R z_{h/2}},
\]
where $\mathcal R$ denotes the average over the $2^d$ fine control volumes contained in a coarse one. We use the Euclidean norm for vectors and the Frobenius norm for matrices. The rate in each row is the logarithm to base two of the preceding difference divided by the current one.
\begin{table}[htbp]\centering\small
\caption{Successive time step differences at $T=0.04$ on $16^2$ and $6^3$ cells. The finest time step is $0.000625$.}\label{tab:time}
\begin{tabular}{ccrrrrrr}\toprule
$d$&$\dt$&$e_{\dt}(\bm u)$&rate&$e_{\dt}(\mathbb F)$&rate&$e_{\dt}(\theta)$&rate\\\midrule
2&0.02&$\ee{1.608}{-4}$&--&$\ee{2.011}{-4}$&--&$\ee{1.007}{-5}$&--\\
&0.01&$\ee{8.973}{-5}$&0.842&$\ee{9.663}{-5}$&1.058&$\ee{5.060}{-6}$&0.993\\
&0.005&$\ee{4.720}{-5}$&0.927&$\ee{4.712}{-5}$&1.036&$\ee{2.533}{-6}$&0.998\\
&0.0025&$\ee{2.418}{-5}$&0.965&$\ee{2.323}{-5}$&1.020&$\ee{1.267}{-6}$&1.000\\
&0.00125&$\ee{1.224}{-5}$&0.983&$\ee{1.153}{-5}$&1.011&$\ee{6.336}{-7}$&1.000\\
\midrule
3&0.02&$\ee{8.196}{-5}$&--&$\ee{1.241}{-4}$&--&$\ee{1.092}{-5}$&--\\
&0.01&$\ee{4.525}{-5}$&0.857&$\ee{6.048}{-5}$&1.037&$\ee{5.513}{-6}$&0.986\\
&0.005&$\ee{2.381}{-5}$&0.926&$\ee{2.973}{-5}$&1.025&$\ee{2.769}{-6}$&0.994\\
&0.0025&$\ee{1.223}{-5}$&0.962&$\ee{1.472}{-5}$&1.014&$\ee{1.387}{-6}$&0.997\\
&0.00125&$\ee{6.195}{-6}$&0.981&$\ee{7.322}{-6}$&1.007&$\ee{6.944}{-7}$&0.998\\
\bottomrule\end{tabular}
\end{table}
\begin{table}[htbp]\centering\small
\caption{Successive mesh differences. The second column gives the two values of $1/h$.}\label{tab:space}
\begin{tabular}{ccrrrrrr}\toprule
$d$&grids&$e_h(\bm u)$&rate&$e_h(\mathbb F)$&rate&$e_h(\theta)$&rate\\\midrule
2&$8\to16$&$\ee{1.133}{-3}$&--&$\ee{2.127}{-4}$&--&$\ee{4.799}{-4}$&--\\
&$16\to32$&$\ee{2.913}{-4}$&1.959&$\ee{5.779}{-5}$&1.880&$\ee{1.192}{-4}$&2.010\\
&$32\to64$&$\ee{7.234}{-5}$&2.009&$\ee{1.515}{-5}$&1.932&$\ee{2.934}{-5}$&2.022\\
&$64\to128$&$\ee{1.771}{-5}$&2.030&$\ee{4.054}{-6}$&1.902&$\ee{7.135}{-6}$&2.040\\
\midrule
3&$4\to8$&$\ee{2.403}{-3}$&--&$\ee{2.467}{-4}$&--&$\ee{1.991}{-3}$&--\\
&$8\to16$&$\ee{7.638}{-4}$&1.654&$\ee{8.338}{-5}$&1.565&$\ee{5.059}{-4}$&1.977\\
&$16\to32$&$\ee{2.020}{-4}$&1.919&$\ee{2.419}{-5}$&1.785&$\ee{1.267}{-4}$&1.998\\
\bottomrule\end{tabular}
\end{table}

The temporal rates in Table~\ref{tab:time} approach one. In Table~\ref{tab:space}, we fix $\dt=0.00125$ and $T=0.02$ on the square, and $\dt=0.004$ and $T=0.012$ on the cube. The successive differences decrease under mesh refinement. For the deformation gradient, the rates on the last two pairs of meshes are $1.902$ and $1.785$ in two and three dimensions, respectively. These rates are affected by the smoothness of the data and, in the three-dimensional test, by the short time interval. In addition, the averaging $\mathcal R$ contributes an $O(h^2)$ difference for smooth functions. The first order upwind flux therefore remains consistent with the rates in the table.

\subsection{Evolution of the two-dimensional perturbations}
We take $a=0.05$, $b=\eta=0$ and $\dt=0.025$. Figure~\ref{fig:square} shows the evolution on $64^2$ cells. Although $\mathbb F_0=\mathbb I$, the stretching term in \eqref{eq:rec} produces a deformation. The temperature increases from its initial value owing to viscous heating. The maximum of $\nn{\mathbb F-\mathbb I}$ over the output times is $2.0924\times 10^{-2}$ at $t=0.2$, whereas $\nn{\theta-1}$ attains its maximum $1.5914\times 10^{-4}$ at $t=0.5$. Repeating the computation on $128^2$ cells up to $t=0.6$, we obtain $2.0931\times 10^{-2}$ and $1.5951\times 10^{-4}$ at the same two times.
\begin{figure}[htbp]\centering
\newplot{.96\linewidth}{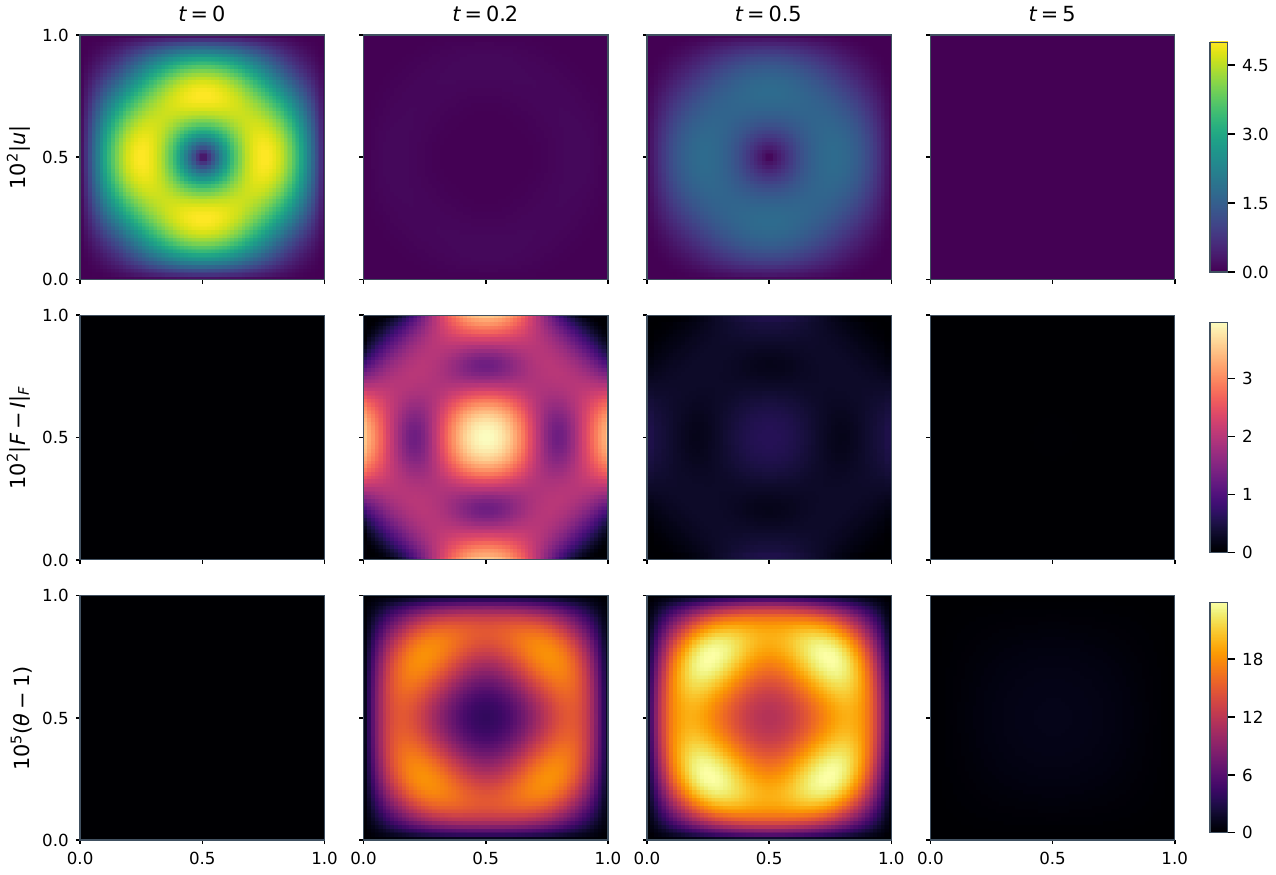}
\caption{Velocity magnitude, deformation and temperature rise on $64^2$ cells. The scale in each row is fixed in time.}\label{fig:square}
\end{figure}

Figure~\ref{fig:F} gives the four components of $\mathbb F$. Near the centre the off-diagonal components have opposite signs. The diagonal components vary about one. To compare the decay in different norms, we also calculate $\|z\|_{\infty,h}=\max_P |z_P|$. The maximum of $\|\mathbb F-\mathbb I\|_{\infty,h}$ occurs at $t=0.175$, one step before the maximum in the discrete $L^2$ norm. Both temperature norms attain their maxima at $t=0.5$.
\begin{figure}[htbp]\centering
\newplot{.59\linewidth}{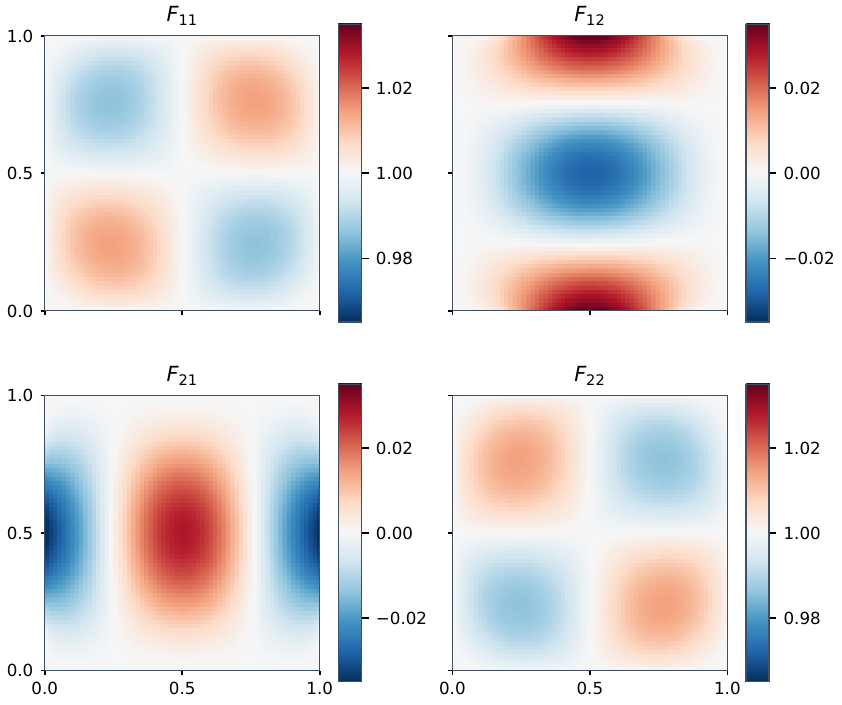}
\caption{Components of $\mathbb F$ at $t=0.2$ on $64^2$ cells. The colour scales are centred at one for the diagonal entries and at zero for the other entries.}\label{fig:F}
\end{figure}
\begin{figure}[htbp]\centering
\newplot{.97\linewidth}{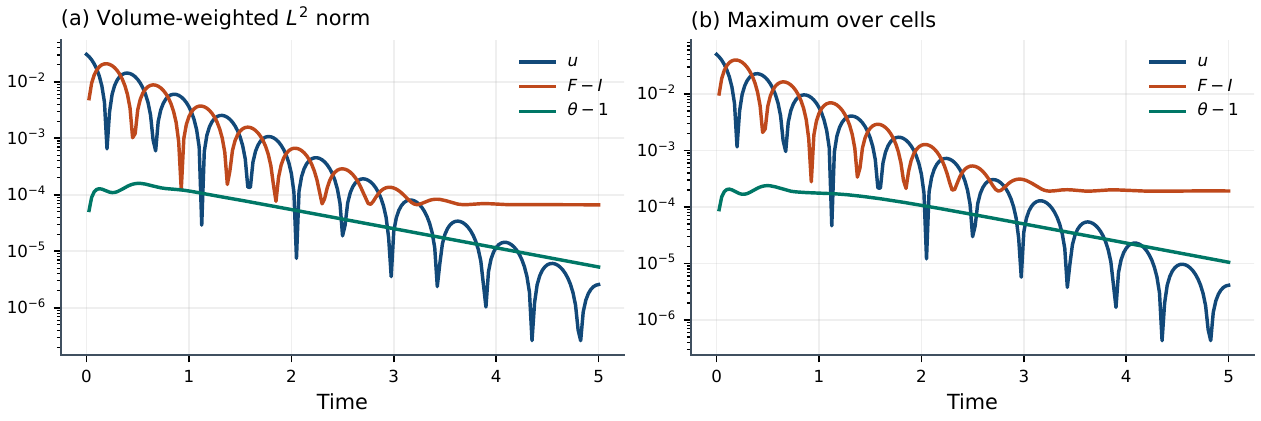}
\caption{Perturbation norms on $64^2$ cells. Zero values are omitted on logarithmic axes.}\label{fig:max}
\end{figure}
At $t=5$ the three discrete $L^2$ norms in Figure~\ref{fig:max} are $2.569\times 10^{-6}$, $6.639\times 10^{-5}$ and $5.259\times 10^{-6}$, respectively. Thus the deformation has the largest residual at this time.

\subsection{Relaxation and dissipation of the relative free energy}
We use $\dt=0.025$ and $T=5$ in Figure~\ref{fig:mixed}. In the mixed case we choose $a=-b=\eta=5\times 10^{-4}$. On $24^2$ cells the initial norms of $\bm u$, $\mathbb F-\mathbb I$ and $\theta-1$ are $3.062\times 10^{-4}$, $1.912\times 10^{-4}$ and $2.500\times 10^{-4}$, respectively. At $T=5$ they decrease to $1.773\times 10^{-8}$, $2.560\times 10^{-6}$ and $5.040\times 10^{-6}$. For comparison, we also perturb the velocity and the deformation gradient separately. The velocity and the deformation exhibit damped oscillations.
\begin{figure}[htbp]\centering
\newplot{.93\linewidth}{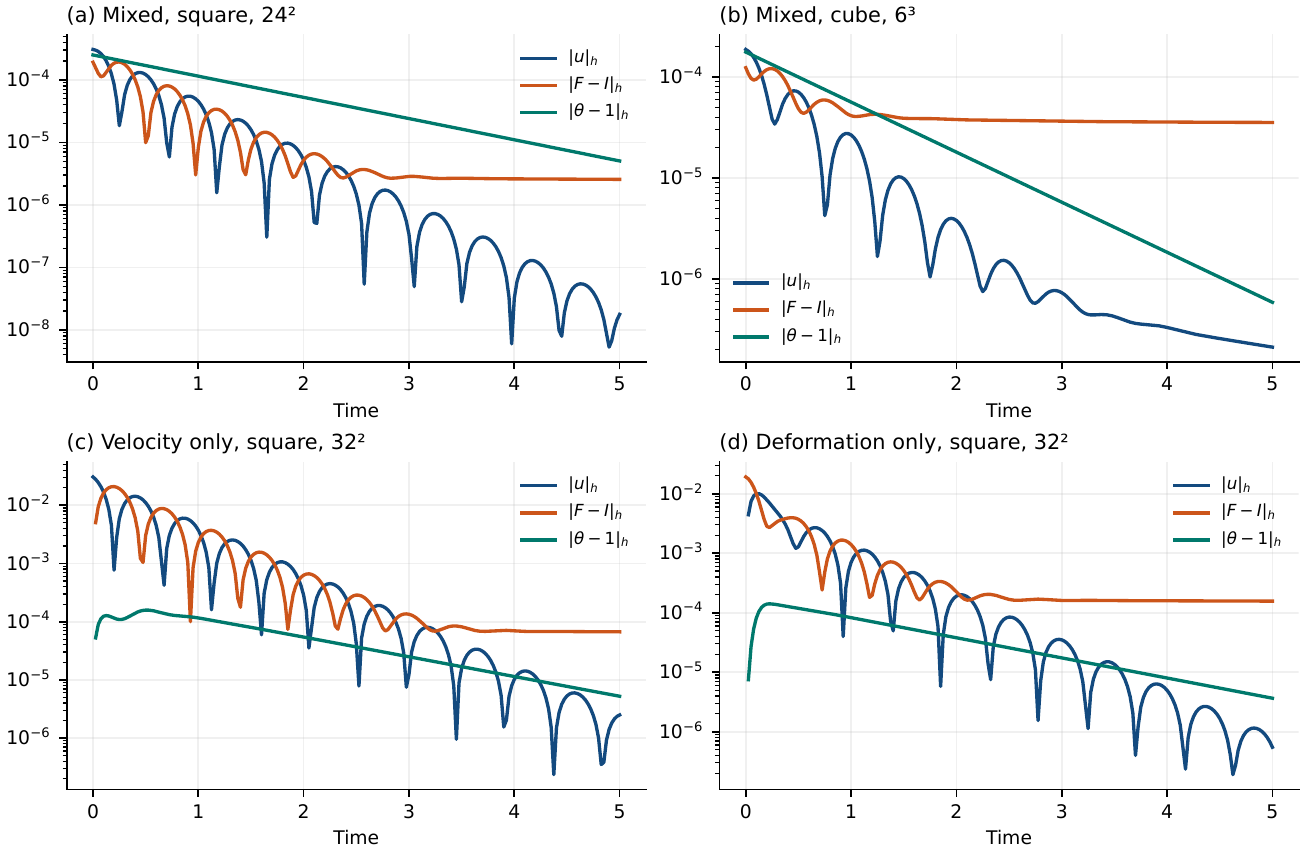}
\caption{Discrete $L^2$ norms for mixed initial data on the square and the cube, and for single perturbations on the square. In (c) $a=0.05$ and in (d) $\eta=0.05$, with the other two amplitudes zero.}\label{fig:mixed}
\end{figure}

To examine the spatial derivatives, we also calculate on the square
\[
 Z_h^2=\sum_{|\gamma|\leq 2}\big(\nn{\partial_h^\gamma\bm u}^2
 +\nn{\partial_h^\gamma(\mathbb F-\mathbb I)}^2
 +\nn{\partial_h^\gamma(\theta-1)}^2\big).
\]
We take centred differences in the interior and second order one-sided differences at the ends of each line of cell centres. We apply these differences twice for the second derivatives. For the mixed data $Z_h$ decreases from $0.03380$ to $0.000585$. For $\eta=0.05$ and $a=b=0$, the values of $\nn{\mathbb F-\mathbb I}$ at $T=5$ are $9.63\times 10^{-4}$, $2.62\times 10^{-4}$ and $1.57\times 10^{-4}$ on $12^2$, $24^2$ and $32^2$ cells. Thus the residual deformation depends on the mesh.

For $\bm u_0=\bm 0$, $\mathbb F_0=\mathbb I$ and $\theta_0=1$ the computed solution remains at equilibrium for five steps of length $0.1$ on $6^3$ cells. Keeping $b=\eta=0$ and taking $a=0.01,0.05,0.1$ with $\dt=0.025$, we obtain the respective maxima $2.37\times 10^{-6}$, $5.87\times 10^{-5}$ and $2.32\times 10^{-4}$ of $\nn{\theta-1}$ on $[0,5]$. This dependence on $a$ is approximately quadratic, in agreement with the form of the heat source.
\begin{figure}[htbp]\centering
\newplot{.93\linewidth}{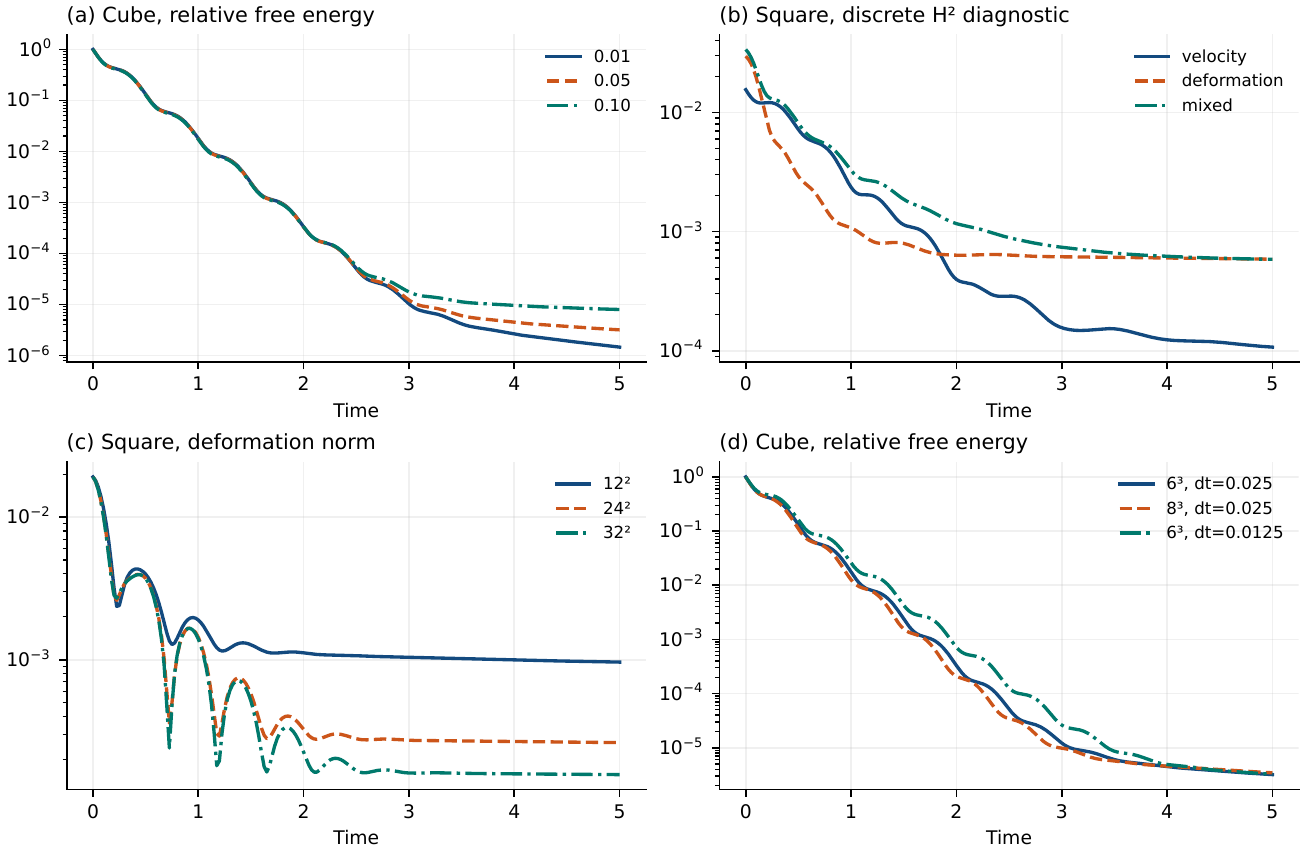}
\caption{(a) Relative free energy for three velocity amplitudes on $6^3$ cells. (b) $Z_h$ on $24^2$ cells for perturbations of amplitude $5\times 10^{-4}$. (c) Deformation for $\eta=0.05$. (d) Relative free energy for $a=0.05$ on two grids and with two time steps.}\label{fig:energy}
\end{figure}

In Figure~\ref{fig:energy} we use $E_h$ defined in \eqref{eq:energy}. We evaluate all the terms in \eqref{eq:free} at each time step, including the wall contribution. Across the 63 computations (6454 time steps, including the comparison of the two solvers), the largest absolute defect in \eqref{eq:free} is $4.51\times 10^{-17}$ (rounded). The largest absolute value of $V^{-1}\sum_{f\subset\partial P}\phi_{Pf}$ is $7.72\times 10^{-10}$ (rounded). These quantities measure the accuracy of the discrete balances. In contrast, the cell velocity need not satisfy $B\bm u=0$. For $a=0.05$ and $b=\eta=0$ on $6^3$ cells, the maximum of $\|B\bm u\|_{\infty,h}$ over the computed time levels is $0.000596$, $0.00440$ and $0.0140$ for $\beta=0.01,0.1,1$, respectively.

For $(a,b,\eta)=(0.2,-0.75,0)$ on $6^3$ cells, we take ten steps of length $0.2$. The minimum temperature over the initial and computed states is $0.32408$, as required by \eqref{eq:minimum}. The transient growth of a single perturbation is compatible with the monotonicity of $E_h$, since the identity controls the sum of the three contributions. The computations use finite time intervals on the square and the cube, and $Z_h$ measures spatial derivatives through second order. The functional $\mathcal H(t)$ in Theorem~\ref{th1.2} is a higher order continuous energy on a $\mathcal{C}^3$ domain and also contains time derivatives. Accordingly, we use the computations to examine the relaxation mechanism, rather than to estimate the exponential rate in Theorem~\ref{th1.2}.
\FloatBarrier

\subsection{Three-dimensional evolution}
In the unit cube, we choose $a=0.05$, $b=\eta=0$, $\dt=0.025$ and $T=1$. Figure~\ref{fig:cube} shows the solution on $32^3$ cells. For comparison we also carried out the computation on $20^3$ cells. On the latter grid $\nn{\mathbb F-\mathbb I}$ and $\nn{\theta-1}$ reach their sampled maxima at $t=0.175$ and $t=0.45$, respectively.
\begin{figure}[htbp]\centering
\newplot{.95\linewidth}{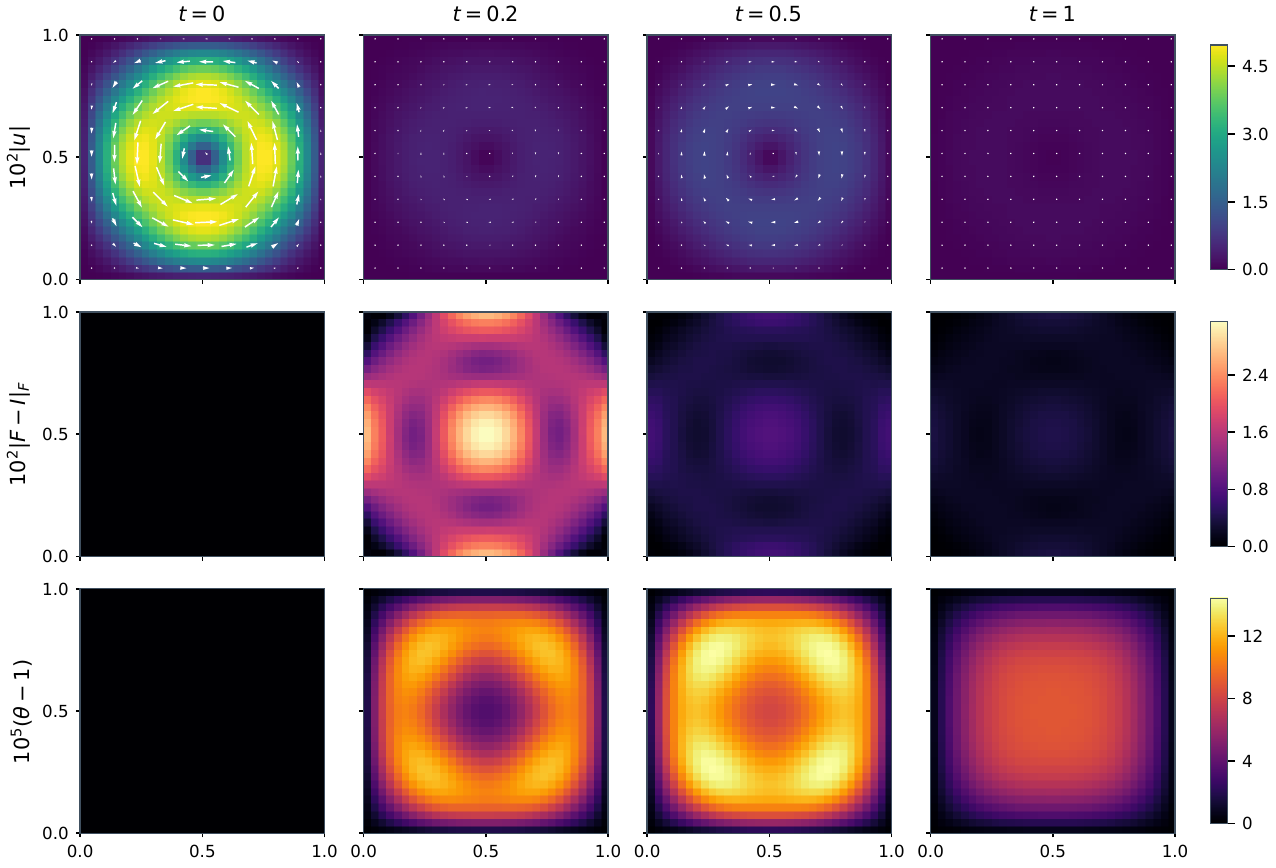}
\caption{Sections at $x_3=0.5$ on $32^3$ cells. We average the indicated scalars and the in-plane velocity components on the two adjacent layers. The arrows and each row of colours have fixed scales.}\label{fig:cube}
\end{figure}

On $32^3$ cells, the maxima occur at the same two times and have values $1.233\times 10^{-2}$ and $6.832\times 10^{-5}$, respectively. At $t=1$ the two norms have decreased to $1.786\times 10^{-3}$ and $3.946\times 10^{-5}$. The relative free energy decreases from $1.758\times 10^{-4}$ to $1.833\times 10^{-6}$.
Figure~\ref{fig:volume} gives the streamlines of the instantaneous velocity and the level surfaces of the deformation. We fix the scale for the speed. In order to compare the shapes of the surfaces as the magnitude changes, we choose half the maximum of $|\mathbb F-\mathbb I|$ at each time. The numerical values of the levels are indicated above the surfaces.
\begin{figure}[htbp]\centering
\newplot{.95\linewidth}{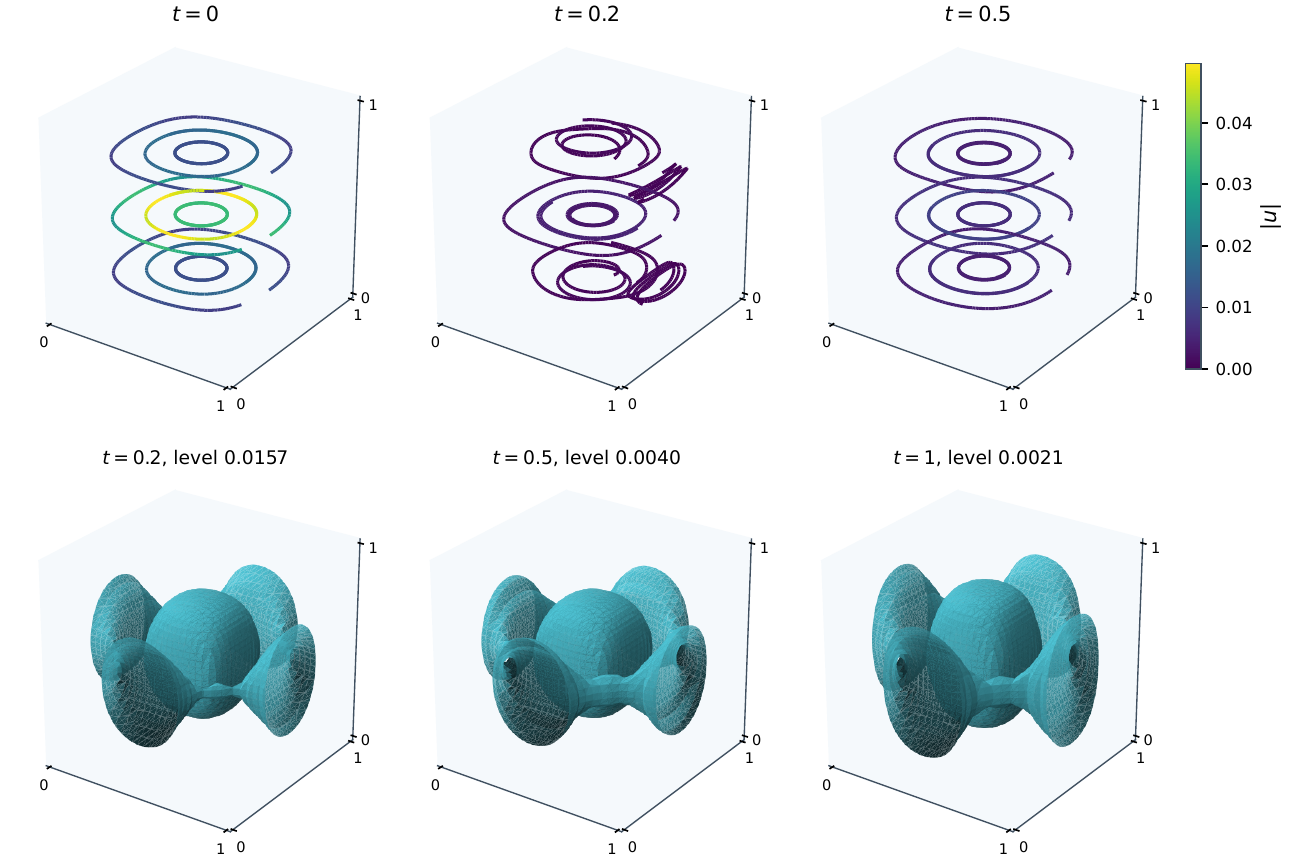}
\caption{Streamlines coloured by speed and level surfaces of $|\mathbb F-\mathbb I|$ on $32^3$ cells. The reconstructions use trilinear interpolation of velocity and piecewise linear interpolation of the deformation magnitude on tetrahedra.}\label{fig:volume}
\end{figure}
\begin{figure}[htbp]\centering
\newplot{.99\linewidth}{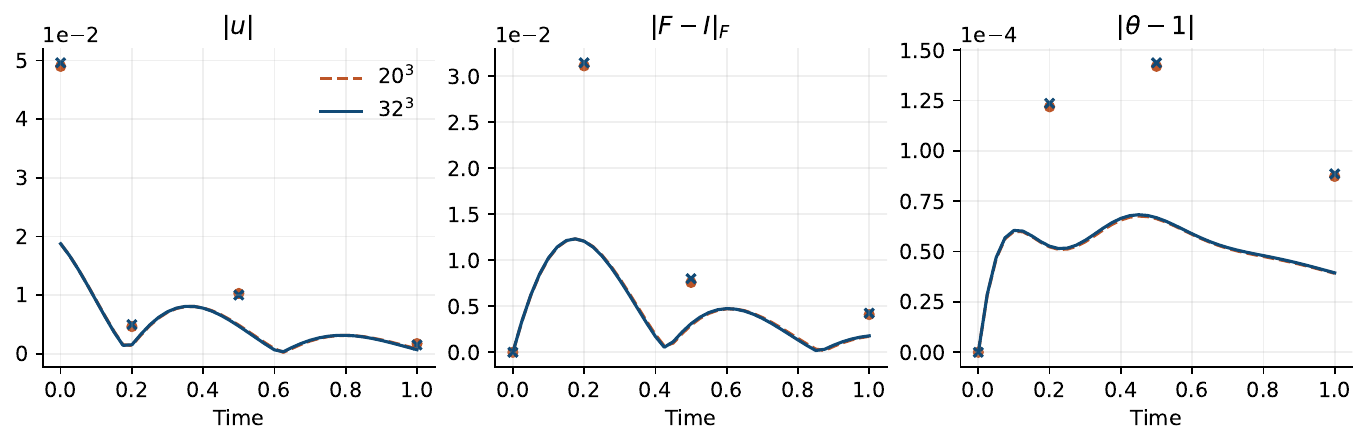}
\caption{Perturbations on the cube. Lines give the discrete $L^2$ norms at every step. Circles ($20^3$) and crosses ($32^3$) give the maximum norms at the four saved times.}\label{fig:cubenorm}
\end{figure}
The maximum norms in Figure~\ref{fig:cubenorm} are taken over the whole cube. On $32^3$ cells, $\|\bm u\|_{\infty,h}$ decreases from $4.959\times 10^{-2}$ to $4.977\times 10^{-3}$ at $t=0.2$, then increases to $1.001\times 10^{-2}$ at $t=0.5$. During the latter interval $\|\mathbb F-\mathbb I\|_{\infty,h}$ decreases from $3.145\times 10^{-2}$ to $8.000\times 10^{-3}$. At $t=1$ the maximum temperature perturbations on $20^3$ and $32^3$ cells are $8.73\times 10^{-5}$ and $8.86\times 10^{-5}$, respectively.

\subsection{Effect of the time step on the perturbation maxima}
For $a=0.05$, $b=\eta=0$, we repeat the computation with half the time step. Let $t_{\mathbb F}$ and $t_\theta$ be the first sampled times at which the corresponding discrete $L^2$ norms attain their maxima on $[0,5]$.
\begin{table}[htbp]\centering\small
\caption{Peak times and amplitudes for a velocity perturbation.}\label{tab:peak}
\begin{tabular}{ccccccc}\toprule
Grid&$\dt$&$t_{\mathbb F}$&$\max\nn{\mathbb F-\mathbb I}$&$t_\theta$&$\max\nn{\theta-1}$&$E_h(5)/E_h(0)$\\\midrule
$32^2$&0.025&0.2000&$\ee{2.091}{-2}$&0.5250&$\ee{1.580}{-4}$&$\ee{4.813}{-6}$\\
$32^2$&0.0125&0.1875&$\ee{2.219}{-2}$&0.5125&$\ee{1.885}{-4}$&$\ee{2.325}{-6}$\\
$8^3$&0.025&0.1750&$\ee{1.221}{-2}$&0.4750&$\ee{6.323}{-5}$&$\ee{3.442}{-6}$\\
$8^3$&0.0125&0.1875&$\ee{1.298}{-2}$&0.4875&$\ee{7.533}{-5}$&$\ee{3.297}{-6}$\\
\bottomrule\end{tabular}
\end{table}

In all four computations in Table~\ref{tab:peak}, the deformation reaches its maximum before the temperature perturbation. The maximum temperature norm increases by about $19\%$ on each grid when the time step is halved. Thus the ordering of the two maxima persists in these tests, while the amplitudes remain sensitive to the time step.
\FloatBarrier
\endgroup
\section{Conclusions}\label{sec:discussion}
The decay mechanism in Theorem~\ref{th1.2} is obtained by combining the basic energy law with estimates for higher spatial and time derivatives. The velocity and temperature are dissipated directly by viscosity and heat conduction, whereas the deformation enters the dissipative estimate through its coupling with the velocity. The functional $\mathcal H(t)$ includes these higher order contributions. The computations display the corresponding relaxation at the level of the solution and its spatial derivatives. In particular, the velocity and the deformation can exhibit damped oscillations while the temperature responds to viscous heating.

This coupling also accounts for the order of the peaks in the velocity-driven tests. Initially $\mathbb F=\mathbb I$ and $\theta=1$. The velocity first generates a deformation through the stretching term $(\nabla\bm u)\mathbb F$, and the same velocity field produces heat through $2\mu\mathcal D(\bm u):\mathcal D(\bm u)$. Hence the deformation reaches its sampled maximum before the temperature perturbation in the computations reported in Table~\ref{tab:peak}. The maxima in the discrete $L^2$ and maximum norms need not occur at the same time, since the former measures the integrated perturbation and the latter follows its local concentration.

The growth of an individual component is consistent with the energy identities. In \eqref{rest:mech}, the elastic term exchanges energy between the velocity and the deformation, while their sum is non-increasing. In the heat equation, viscous heating can raise the temperature even when the mechanical energy decreases. The relative free energy identity \eqref{eq:relative} combines these effects: both viscous heating and heat conduction contribute nonnegative dissipation terms after multiplication by $\Psi'(\theta)$. The initial temperature rise and the later decay in the numerical experiments follow this balance.

The finite volume scheme is built around the same balance. The same discrete symmetric gradient enters the viscous operator and the heat source, and the two factors in the elastic stress are chosen so that their contributions cancel in the mechanical energy identity. The pressure correction gives a balanced convective flux, from which the nonnegativity of the upwind terms follows. The additional terms $N_m$ and $N_\theta$ in \eqref{eq:free} record the dissipation introduced by time discretization, transport and stabilization. The computed defects in \eqref{eq:free} are at the level of round-off, so the numerical results reflect the identity used in the analysis.

The quantities $E_h$, $Z_h$ and $\mathcal H$ serve different purposes. The relative free energy $E_h$ contains the discrete $L^2$ contributions of the three perturbations and satisfies the unconditional monotonicity estimate. The quantity $Z_h$ adds spatial differences through second order and gives a closer view of the norm appearing in the continuous theory. Theorem~\ref{th1.2} also includes time derivatives and assumes a $\mathcal{C}^3$ boundary, while the numerical domains are a square and a cube. The numerical decay rates are therefore not identified with the constant $C$ in the theorem.

The remaining mesh and time-step dependence is connected with the transport and stabilization terms. The first order upwind flux adds numerical dissipation, and the recovery step does not impose the continuous determinant and divergence constraints as separate algebraic conditions. This is visible in the residual deformation at $T=5$ on different meshes. Halving the time step changes the peak amplitudes but preserves the order of the deformation and temperature peaks in the four tests. These results suggest that the balance between the coupling terms and numerical dissipation deserves attention when choosing the mesh and time step.

\section{Appendix}\label{se6}

\begin{Lemma}\label{le5.1}
If the initial data $\mathbb{F}_{0}$ satisfies
\begin{align*}
\diver\mathbb{F}_{0}^\top=0, \quad \mathbb{F}_{0}^{lk}\nabla_{l}\mathbb{F}_{0}^{ij}-\mathbb{F}_{0}^{lj}\nabla_{l}\mathbb{F}_{0}^{ik}=0,
\quad \det \mathbb{F}_{0}=1,
\end{align*}
then we have $\mathbb{F}$ in \eqref{1.1} satisfies
\begin{align*}
\diver\mathbb{F}^\top=0, \quad \mathbb{F}^{lk}\nabla_{l}\mathbb{F}^{ij}-\mathbb{F}^{lj}\nabla_{l}\mathbb{F}^{ik}=0,
\quad \det \mathbb{F}=1.
\end{align*}
\end{Lemma}
\begin{proof}
The proof can be seen in \cite{Qian-Zhang2010}.
\end{proof}
We will extensively use the following Sobolev interpolation of the Gagliardo-Nirenberg inequality.
\begin{Lemma}\label{le5.3}
Let $0\leq \gamma,\alpha\leq \beta$. Then we have
\begin{align*}
\|\nabla^{\gamma}f\|_{L^p}\lesssim \|\nabla^{\alpha}f\|_{L^q}^{1-\sigma}\|\nabla^{\beta}f\|_{L^r}^{\sigma},
\end{align*}
where $0\leq\sigma\leq1$ and $\gamma$ satisfies
\begin{equation*}
  \frac{\gamma}{d}-\frac1p=\left(\frac{\alpha}{d}-\frac{1}{q}\right)(1-\sigma)+\left(\frac{\beta}{d}-\frac{1}{r}\right)\sigma,
\end{equation*}
for $d=2,3.$
Here, when $p=\infty$, we require that $0<\sigma<1$.
\end{Lemma}
\begin{proof}
See e.g. p.125 in \cite{Nirenberg1959}.
\end{proof}
Then, we shall give the regularity estimates for the Stokes system
\begin{align}\label{2.10}
\begin{cases}
\diver\bm{v}=h,\\
-\Delta \bm{v}+\nabla q=\bm{g}\\
\bm{v}|_{\partial\Omega}=\bm{a}.
\end{cases}
\end{align}
\begin{Lemma}\label{le5.4}
For Stokes system \eqref{2.10} in $\Omega$ with smooth boundary, we have
\begin{align}\label{2.11}
\|\nabla^{k+2}\bm{v}\|_{L^2(\Omega)}+\|\nabla^{k+1}q\|_{L^2(\Omega)}\leq C\{\|h\|_{H^{k+1}(\Omega)}+\|\bm{g}\|_{H^{k}(\Omega)}+\|\bm{a}\|_{H^{k-\frac{1}{2}}(\Omega)}\}
\end{align}
for $k=0,1,2.$
\end{Lemma}
\begin{proof}
We can see the proof in \cite{Matsumura-Nishida1983}.
\end{proof}

\bibliography{bib}
\end{document}